\documentclass[11pt]{article}
\usepackage[T1]{fontenc}
\usepackage{lmodern,amssymb,mathtools,booktabs,longtable,array,enumitem,graphicx,float,microtype}
\usepackage[a4paper,margin=27mm]{geometry}
\usepackage{amsthm,xcolor}
\usepackage[hidelinks]{hyperref}
\usepackage{cleveref}
\newtheorem{theorem}{Theorem}[section]
\newtheorem{lemma}[theorem]{Lemma}
\newtheorem{proposition}[theorem]{Proposition}
\newtheorem{corollary}[theorem]{Corollary}

\theoremstyle{remark}
\newtheorem{remark}[theorem]{Remark}
\numberwithin{equation}{section}
\numberwithin{figure}{section}
\numberwithin{table}{section}
\newcommand{\email}[1]{\href{mailto:#1}{\nolinkurl{#1}}}
\newenvironment{keywords}{\par\small\noindent\textbf{Keywords: }}{\par}
\newenvironment{MSCcodes}{\par\small\noindent\textbf{MSC: }}{\par}
\date{}
\newcommand{\changed}[1]{\ifdefined\ShowChanges{\color{blue}#1}\else#1\fi}
\newcommand{\R}{\mathbb R}
\newcommand{\C}{\mathcal C}
\newcommand{\Pj}{\operatorname{proj}}
\newcommand{\clip}{\operatorname{clip}}

\newcommand{\norm}[1]{\left\lVert#1\right\rVert}
\newcommand{\ip}[2]{\left\langle#1,#2\right\rangle}
\newcolumntype{P}[1]{>{\raggedright\arraybackslash}p{#1}}
\title{Safe Policy Improvement Across Projection-Induced Switches}
\author{Roya Khalili-Amirabadi\thanks{Corresponding author. Co-founder and Researcher, TILDA Research Group, Milan, Italy (\email{roya.khalili.a@tildalab.it}).}\and Mohsen Jalaeian-Farimani\thanks{Department of Electronics, Information and Bioengineering, Politecnico di Milano, Italy (\email{mohsen.jalaeian@polimi.it}).}}
\hypersetup{pdfauthor={},pdftitle={},pdfsubject={},pdfkeywords={},pdfcreator={},pdfproducer={}}
\ifdefined\pdfinfoomitdate\pdfinfoomitdate=1\fi
\ifdefined\pdftrailerid\pdftrailerid{}\fi
\begin{document}
\maketitle
\begin{abstract}
Projection-based safety filters can prevent continuous feasible
policies from realizing a frozen policy-improvement target,
even when their class contains an optimal controller.
We establish separation and perturbation certificates and
derive exact uniform defect floors in scalar and coupled
linear--quadratic examples with moving safety constraints.
Under switch-band, density and branch-extension assumptions,
the minimum weighted defect has order $L^{-1}$ for
$L$-Lipschitz policies despite a positive uniform floor.
For convex constrained linear systems, feasible nodal
improvement and interpolation yield a value-error recursion
that tracks both old and updated continuations.
A minimax extension quantifies the cost of additional
stabilizing restrictions. A separate cone-compatible nodal
contraction condition guarantees recursive feasibility and
input-to-state stability under bounded model uncertainty,
disturbances and actuation error.
Exact rational certificates and numerical comparisons
illustrate the structural obstruction, value transfer and
deployment guarantees.
\end{abstract}

\section{Introduction}
Projection-based safety filters preserve constraints but can alter policy sensitivities and the geometry of policy improvement \cite{gros,lin,markgraf}. Beyond a vanishing parameter gradient, a continuous actor may face a structural limitation: the frozen current-policy action value can have separated greedy branches with a positive cost of crossing between them. Containing an optimal controller therefore need not make a policy class closed under intermediate improvement. Failure of improvement closure is established in policy optimization \cite{bhandari,chen2026}; our question is its quantitative realization in filtered constrained control.

For linear dynamics, polytopic constraints and convex quadratic costs, we distinguish the old-continuation target from the value of the fully updated policy. A simultaneous update can be optimal while failing a tighter uniform frozen-target test. This distinction motivates a transfer analysis that retains both old and new continuation errors instead of assuming a continuously realizable greedy selector.

The linear--quadratic setting is chosen as a tractable
benchmark in which optimal control is well understood.
It allows the obstruction to continuous frozen-policy
improvement to be isolated even when direct optimal-control
methods are available. The analysis addresses this
improvement architecture and its attainable targets.

The central result is a quantified failure of continuous-policy improvement closure. Theorem~\ref{thm:coupled} gives an exact $1/7$ floor for a coupled linear-quadratic family with moving safety constraints, on both the full state square and a positive-volume interior band. The floor holds throughout an explicit model neighborhood, even though an optimal affine nominal controller is available. Theorems~\ref{thm:robustbarrier} and~\ref{thm:band} establish perturbation persistence and a conditional uniform--weighted regularity tradeoff.

Explicit MPC constructs optimal piecewise affine feedback
for constrained linear--quadratic problems
\cite{Bemporad2002ExplicitLQR}.
Approximate MPC preserves feasibility or closed-loop guarantees
under suitable approximation conditions
\cite{jones,Hertneck2018ApproxMPC}.
Nonparametric constructions provide complementary
coverage-based performance guarantees
\cite{castellano,castellano_mpc}.
Our question concerns uniform realization of an intermediate
frozen-policy improvement target by continuous feasible actors.
The positive construction uses established interpolation and
Bellman arguments \cite{bertsekas,scherrer}, while retaining
both old and updated continuation errors.
Robust MPC, predictive filters and Lyapunov tools
\cite{didier,giesl,rubagotti,wabersich}
support the deployment guarantees.
Supporting Details, Section~\ref{S-app:comparison}, gives the detailed
comparison. Lyapunov-based policy learning provides a related framework
for safe continuous control \cite{chow}.

The main contributions are as follows.
\begin{enumerate}[label=\textup{(C\arabic*)},leftmargin=*]
\item \changed{\textbf{Exact obstruction with moving constraints.} Corollary~\ref{cor:reject} and Theorem~\ref{thm:coupled} establish exact uniform floors of $5/22$ and $1/7$, respectively. The coupled floor holds over all continuous feasible actors, on an interior band and throughout a model neighborhood, despite the existence of an optimal affine nominal controller.}
\item \textbf{Uniform--weighted regularity tradeoff.} A positive-measure switch band, bounded-density measure and feasible Lipschitz branch extensions yield matching $\Theta(L^{-1})$ weighted error, while the uniform floor stays positive. These conditions exclude an unqualified claim for arbitrary occupancy measures.
\item \changed{\textbf{Continuation-aware value transfer.} Feasible piecewise affine (PWA) interpolation and validated global nodal solves yield value convergence while retaining both continuations. The statement does not require uniform realization of the frozen greedy map. A minimax extension exposes the price of stabilizing restrictions.}
\item \textbf{Finite deployment certificates.} Cone-compatible meshes transfer robust nodal contraction to the full actor. Exact certificates and computational comparisons distinguish structural defects, minimax accuracy, stability and construction/evaluation cost.
\end{enumerate}

Sections~2--4 quantify the constrained-control obstruction. Sections~5--7 establish value transfer, uncertain deployment and performance implications. Section~8 gives computational evidence; Section~9 discusses the scope. Proofs of all theorems, propositions, lemmas and corollaries stated here are included in the article; auxiliary results and full numerical protocols are provided in the Supporting Details at the end of this document.

\section{Minimal control problem and the objects to distinguish}
We first fix the constrained control benchmark and distinguish parameter stationarity, feasible-action stationarity and global improvement defects.

\subsection{Model, safety, and comparison problem}
The comparison problem uses a common invariant domain so that feasibility and policy values are defined at every stage.

Let $T\ge1$, $x_t\in\R^n$, $u_t\in\R^m$, and
\begin{equation}\label{eq:dynamics}
x_{t+1}=Ax_t+Bu_t,\qquad t=0,\ldots,T-1.
\end{equation}
The model is deterministic and known. Vector norms are Euclidean and matrix norms are the induced Euclidean operator norm unless explicitly stated otherwise. The matrices and all cost/constraint data are known. Let $X_s\subseteq X\subset\R^n$ and $U\subset\R^m$ be nonempty compact convex polytopes. We assume $X_s$ is control invariant:
\begin{equation}\label{eq:invariant}
\C(x):=U_s(x)=\{u\in U:Ax+Bu\in X_s\}\ne\varnothing\quad(x\in X_s).
\end{equation}
We work in the relative affine hull if $X_s$ is lower dimensional. Quadratic stage costs $\ell_t(x,u)$ are jointly convex, and $\phi(x)$ is convex quadratic. They need not be positive definite. The graph
\[
\mathcal H=\{(x,u):x\in X_s,\ u\in\C(x)\}
\]
is a compact convex polytope. The benchmark is
\begin{equation}\label{eq:problem}
V_t^*(x)=\min\left\{\sum_{j=t}^{T-1}\ell_j(x_j,u_j)+\phi(x_T):\eqref{eq:dynamics},\ x_t=x,\ x_j\in X_s,\ u_j\in U\right\}.
\end{equation}
All future states, including $x_T$, must belong to $X_s$. Invariance ensures feasibility for every horizon. If $X_s$ is a proper inner approximation of the states feasible for the original $X$-constrained problem, its optimal value can be larger. Every optimality statement below is relative to \eqref{eq:problem}; no bound on that conservatism is supplied.

A nominal actor $v_t$ is executed through
\begin{equation}\label{eq:filter}
\pi_t(x)=F(x,v_t(x)),\qquad F(x,v)=\Pj_{\C(x)}v.
\end{equation}
Differentiable optimization layers provide a framework
for differentiating through constrained action maps
\cite{amos}. 
Feasible policies satisfy $\pi_t(x)\in\C(x)$ for every $x$. Their values and frozen action values are
\begin{equation}\label{eq:values}
\begin{aligned}
V_T^\pi&=\phi,\\
V_t^\pi(x)&=\ell_t(x,\pi_t(x))+V_{t+1}^\pi(Ax+B\pi_t(x)),\\
Q_t^\pi(x,u)&=\ell_t(x,u)+V_{t+1}^\pi(Ax+Bu),\\
Q_t^*(x,u)&=\ell_t(x,u)+V_{t+1}^*(Ax+Bu).
\end{aligned}
\end{equation}

For $X_s=\{x:H_sx\le h_s\}$ and $U=\{u:H_uu\le h_u\}$, the state-dependent fibers have the explicit form
\begin{equation}\label{eq:explicitfibers}
\C(x)=\{u:H_uu\le h_u,\ H_sBu\le h_s-H_sAx\}.
\end{equation}
Thus convexity is a property of the joint state--action graph, not just of each action fiber. This will certify interpolation between different states.

Exact filtering preserves $X_s$ at each time by induction. Feasible approximate filtering does so as well. A merely small constraint residual is not exact safety; infeasible numerical outputs are not admitted into the theorem.

\subsection{Parameter stationarity, action stationarity, and global defects}
With the benchmark fixed, we separate a gradient lost through projection from optimality of the executed action.

For differentiable $u\mapsto Q_t^\pi(x,u)$ define
\begin{equation}\label{eq:G}
G_\alpha^\pi(t,x,u)=\frac{u-\Pj_{\C(x)}(u-\alpha\nabla_uQ_t^\pi(x,u))}{\alpha}.
\end{equation}
Projection optimality gives $G_\alpha^\pi=0$ exactly when
$\ip{\nabla_u Q_t^\pi}{w-u}\ge0$ for every feasible $w$. It is a constrained first-order condition, not generally a global optimality condition. With $q(u)=(u-1/2)^2$ on $[0,1]$ and $u=\clip(\theta,0,1)$, every $\theta>1$ has zero parameter gradient; the executed $u=1$ has $G_1=1$. This elementary saturation example illustrates the distinction
between parameter stationarity and feasible-action stationarity
\cite{gros,lin}.

Filtered continuation values need not be smooth or convex. We therefore use the well-defined global quantities
\begin{align}\label{eq:defects}
m_t^\pi(x)&=\min_{u\in\C(x)}Q_t^\pi(x,u),\\
b_t(\sigma\mid\pi;x)&=Q_t^\pi(x,\sigma_t(x))-m_t^\pi(x),&
g_t^\pi(x)&=V_t^\pi(x)-m_t^\pi(x).\nonumber
\end{align}
For continuous PWA policies the minimum exists by continuity and compactness. The global defect is stronger than a first-order residual. It never substitutes a selected derivative at a kink. The constructive theorem establishes uniform convergence of policy values and, consequently, vanishing global
self-defects.

A global performance bound also needs an attainable target. Neither universal approximation of continuous functions nor fitting finitely many nodes establishes uniform realizability of the frozen greedy map. The next section gives a quantitative certificate of this obstruction.

\section{Structural certificates for a positive continuous-actor defect}\label{sec:structural}
The scalar calculation below is one instance of a separation criterion. Let $D$ be a compact state domain, $\mathcal U$ a compact action set, and $\C(x)\subseteq\mathcal U$ nonempty and compact. For a continuous objective $q$ set
\[
\begin{gathered}
m(x)=\min_{u\in\C(x)}q(x,u),\qquad b(x,u)=q(x,u)-m(x),\\
\mathfrak c(q,\C)=\inf_{\substack{\sigma\text{ continuous}\\\sigma(x)\in\C(x)}}\sup_{x\in D}b(x,\sigma(x)).
\end{gathered}
\]
Assume the displayed policy class is nonempty. This is an objective-gap certificate; discontinuity of an optimizer alone does not supply its positive numerical value.
The quantity $\mathfrak{c}(q, \C)$ is a uniform
greedy-approximation defect for a fixed objective.
It is related to the inherent greedy error studied in
classification-based approximate policy iteration
\cite{Lazaric2016CBPI,Farahmand2015CAPI}.
The classical quantity uses a distribution-weighted loss
and a worst case over reference policies. Here the objective
is fixed, the error is measured uniformly over states,
and the feasible action fibers may depend on the state.

\begin{proposition}[A path-separation certificate]\label{prop:path}
Let $\gamma:[0,1]\to D$ be continuous and let $\psi$ be continuous on the feasible state--action graph over this path. Suppose $a_0,a_1,c_0>0$ satisfy
\begin{align*}
b(\gamma(0),u)&\ge a_0 &&\text{if }u\in\C(\gamma(0)),\ \psi(\gamma(0),u)\ge0,\\
b(\gamma(1),u)&\ge a_1 &&\text{if }u\in\C(\gamma(1)),\ \psi(\gamma(1),u)\le0,\\
b(\gamma(s),u)&\ge c_0 &&\text{if }u\in\C(\gamma(s)),\ \psi(\gamma(s),u)=0.
\end{align*}
Then $\mathfrak c(q,\C)\ge c:=\min\{a_0,a_1,c_0\}$.
\end{proposition}
\begin{proof}
If a continuous feasible policy had supremum defect below $c$, the first two inequalities would force opposite strict signs of $s\mapsto\psi(\gamma(s),\sigma(\gamma(s)))$ at the endpoints. The intermediate value theorem gives a zero, where the third inequality contradicts that strict bound. Thus every such policy has supremum defect at least $c$.
\end{proof}
The separator may depend on state and action, allowing moving fibers and multidimensional actions. The certificate reduces the obstruction to explicit endpoint and crossing inequalities.

\subsection{Persistence under changes in objective and feasible fibers}
We next quantify whether a positive obstruction survives perturbations of both the objective and the admissible actions.

For compact sets define the Hausdorff distance
\[
d_{\rm H}(C,E)=\max\{\sup_{u\in C}\operatorname{dist}(u,E),\ \sup_{v\in E}\operatorname{dist}(v,C)\}.
\]
\begin{theorem}[Stability of the uniform obstruction]\label{thm:robustbarrier}
Suppose $\C$ and $\widetilde\C$ have nonempty compact convex values in a common compact convex $\mathcal U$, and are continuous in Hausdorff distance. Let $q,\widetilde q$ be continuous on $D\times\mathcal U$, with $q$ uniformly $L_u$-Lipschitz in its action argument. If
\[
\sup_x d_{\rm H}(\C(x),\widetilde\C(x))\le\eta_C,\qquad
\sup_{x,u}|q(x,u)-\widetilde q(x,u)|\le\eta_q,
\]
then
\begin{equation}\label{eq:robustbarrier}
\mathfrak c(\widetilde q,\widetilde\C)
\ge \max\{0,\mathfrak c(q,\C)-2(\eta_q+L_u\eta_C)\}.
\end{equation}
The two continuous feasible policy classes are assumed nonempty.
\end{theorem}
\begin{proof}
Matching a minimizer to a nearest point in the other feasible fiber gives
$|m(x)-\widetilde m(x)|\le\eta_q+L_u\eta_C$ in both directions. For any continuous $\widetilde\C$-feasible $\widetilde\sigma$, set $\sigma(x)=\Pj_{\C(x)}\widetilde\sigma(x)$. This policy is continuous: along any convergent state/command sequence, compactness and Hausdorff continuity make each subsequential projection limit feasible and optimal for the limiting projection; its uniqueness identifies the limit. Also $\|\sigma-\widetilde\sigma\|\le\eta_C$. Therefore
\[
b(x,\sigma(x))\le\widetilde b(x,\widetilde\sigma(x))+2(\eta_q+L_u\eta_C).
\]
Take the supremum and then the infimum, using nonnegativity of the defect.
\end{proof}

This is a statement about a uniform objective bound and a uniform distance between feasible fibers. Small perturbations of model coefficients do not automatically imply its premises: nonemptiness and the required fiber bound must be verified. Both objectives must be defined on the common action domain specified in the theorem; an extension outside an original feasible graph is an additional premise, not an implicit extrapolation of a value function. No robustness to unknown plant disturbances is inferred.
For unchanged fibers, a continuous critic with uniform value error $\eta_q$ has closure floor at least $\mathfrak c(q,\C)-2\eta_q$. Thus sufficiently accurate value approximation cannot remove a positive structural floor by itself. This implication concerns a uniform value error, not derivative accuracy or mean training loss.

\subsection{A switch band gives inverse-Lipschitz weighted order}\label{sec:band}
To relate the uniform floor to average error, we impose measure and regularity conditions on a family of crossing paths.

Let $D=Y\times[-r,r]$, where $r>0$, $Y\subset\R^{d-1}$ is a compact box of positive volume, and $\nu$ has density $w$ on $D$ with $0<\rho_0\le w\le\rho_1<\infty$. For $d=1$ use the convention $|Y|=1$. Write $x=(y,s)$. Suppose Proposition~\ref{prop:path} applies on every path $s\mapsto(y,s)$ with the same positive lower certificate $c$. Suppose
\[
|q(x,u)-q(x',u')|\le L_x\|x-x'\|+L_u\|u-u'\|,\qquad
|m(x)-m(x')|\le L_m\|x-x'\|.
\]
One sufficient condition for the latter is Hausdorff-Lipschitz fibers with constant $H_C$; then $L_m\le L_x+L_uH_C$. Set
\[
R_L=\inf_{\substack{\sigma\text{ feasible}\\\operatorname{Lip}(\sigma)\le L}}\int_D b(x,\sigma(x))\,\nu(dx),\qquad
K_L=L_x+L_m+L_uL.
\]
\begin{theorem}[Regularity tradeoff across a switch band]\label{thm:band}
If $2rK_L\ge c$ and $K_L>0$, then
\begin{equation}\label{eq:bandlower}
R_L\ge\frac{\rho_0|Y|c^2}{2K_L}.
\end{equation}
For an upper bound, suppose the fibers are convex and there are globally feasible $L_0$-Lipschitz selections $a_-,a_+$ on $D$, greedy respectively on $s\le0$ and $s\ge0$. Let
$D_a=\sup_D\|a_+-a_-\|>0$ and $B_q=\sup_{x,u\in\C(x)}b(x,u)<\infty$.
For $L>L_0$ with $w_L:=D_a/[2(L-L_0)]\le r$,
\begin{equation}\label{eq:bandupper}
R_L\le\frac{\rho_1|Y|B_qD_a}{L-L_0}.
\end{equation}
Consequently these hypotheses give $R_L=\Theta(L^{-1})$ as $L\to\infty$, in any state dimension, while the uniform defect remains at least $c$.
\end{theorem}
\begin{proof}
For each $y$, a feasible $L$-Lipschitz actor has a defect at least $c$ somewhere along the transverse interval, by Proposition~\ref{prop:path}. Its nonnegative defect is $K_L$-Lipschitz along that interval. The smallest integral of the cone $(c-K_L|s-s_c|)_+$ on an interval of length $2r$, when $c/K_L\le2r$, is the endpoint value $c^2/(2K_L)$. Integrate in $y$ and use $w\ge\rho_0$ to prove \eqref{eq:bandlower}.

For the upper bound put $\eta(s)=\clip((s+w_L)/(2w_L),0,1)$ and
$\sigma_L(x)=(1-\eta(s))a_-(x)+\eta(s)a_+(x)$.
Convexity gives feasibility at each state. Adding and subtracting the two selections at a second state gives
$\operatorname{Lip}(\sigma_L)\le L_0+D_a/(2w_L)=L$.
Its defect vanishes outside $|s|\le w_L$, since the appropriate greedy branch is used there. Inside, the defect is at most $B_q$. The strip has volume $2w_L|Y|$, giving \eqref{eq:bandupper}. The two estimates have matching inverse-$L$ order for fixed data.
\end{proof}

The theorem assumes a positive-measure family of crossing paths and feasible Lipschitz extensions of both branches. A single discontinuity point in several dimensions does not imply this rate. Neither bounded-density nor full-support properties of an arbitrary closed-loop occupancy measure are automatic. The elementary cone and blending arguments are stated explicitly so that their scope is not confused with a general occupancy-measure theorem.
Concentrability conditions in approximate dynamic programming
control the transfer of approximation errors between sampling
and policy-induced state distributions
\cite{Munos2007Lp,MunosSzepesvari2008FVI}.
The present estimate instead quantifies the geometric cost
of crossing separated greedy branches under a prescribed
measure and a Lipschitz constraint on the actor.
Its density assumptions concern that prescribed measure.
\section{Exact projection-induced obstructions}\label{sec:barrier}
The nominal continuation in the next construction is affine. All of its switching geometry is introduced by the Euclidean projection. Fix $\beta>0$ and set $M=1/(4\beta)$. Consider
\begin{equation}\label{eq:barriermodel}
\begin{gathered}
x_{t+1}=u_t,\quad X_s=[-M,1+M],\quad U=[0,1],\quad T=2,\quad\phi=0,\\
\ell_0(x,u)=\beta(u-x)^2,\qquad\ell_1(x,u)=(x-u)^2.
\end{gathered}
\end{equation}
The safe action set is $\C(x)=[0,1]$ at every state, since $[0,1]\subset X_s$. The trajectory cost is $\beta(u_0-x_0)^2+(u_1-u_0)^2$. Its Hessian in $(u_0,u_1)$ is positive definite for every fixed $\beta>0$. The unique optimal policy is
\[
\pi_0^*(x)=\clip(x,0,1),\qquad\pi_1^*(z)=\clip(z,0,1).
\]
Its value is $V_0^*(x)=\beta\operatorname{dist}(x,[0,1])^2$. Thus even the optimal nominal actors can be chosen affine.

Take the old nominal continuation $v_1(z)=2z$ and execute $\pi_1(z)=\clip(2z,0,1)$. Its upper constraint becomes active at $z=1/2$. The continuation value error is
\begin{equation}\label{eq:tail}
V_1^\pi(z)-V_1^*(z)=
\begin{cases}
\min\{z^2,(1-z)^2\},&0\le z\le1,\\
0,&z\notin[0,1].
\end{cases}
\end{equation}
In particular, its uniform continuation-value error is
$\delta_{\mathrm{tail}}=1/4$. Since the first successor is $z=u\in[0,1]$, the frozen action value is
\begin{equation}\label{eq:hump}
q_\beta(x,u)=\beta(u-x)^2+\min\{u^2,(1-u)^2\},\qquad 0\le u\le1.
\end{equation}
The downward kink at $u=1/2$ is caused by the filter's active-set change at the successor state. The unfiltered affine actor has no kink.

\begin{lemma}\label{lem:min}
The minimum of \eqref{eq:hump} is
\begin{equation}\label{eq:mexplicit}
m_\beta(x)=\begin{cases}
\beta x^2,&x\le0,\\
\beta x^2/(1+\beta),&0\le x\le1/2,\\
\beta(1-x)^2/(1+\beta),&1/2\le x\le1,\\
\beta(x-1)^2,&x\ge1.
\end{cases}
\end{equation}
For $0<x<1/2$ the unique minimizer is $\beta x/(1+\beta)$; for $1/2<x<1$ it is $(\beta x+1)/(1+\beta)$. At $x=1/2$ both values are minimizers and their separation is $1/(1+\beta)$.
\end{lemma}
\begin{proof}
On the two action intervals, respectively, completing the square gives
\begin{align*}
\beta(u-x)^2+u^2
&=(1+\beta)\left(u-\frac{\beta x}{1+\beta}\right)^2+\frac{\beta x^2}{1+\beta},\\
\beta(u-x)^2+(1-u)^2
&=(1+\beta)\left(u-\frac{\beta x+1}{1+\beta}\right)^2+\frac{\beta(1-x)^2}{1+\beta}.
\end{align*}
When $0\le x\le1/2$, the first vertex is feasible and its value is no larger than the unconstrained minimum of the second quadratic. The reverse argument holds for $1/2\le x\le1$. At $x=1/2$ the two distinct vertices are both feasible. For $x\le0$, every feasible $u$ satisfies $(u-x)^2\ge x^2$ and the tail term is nonnegative; $u=0$ attains equality. The case $x\ge1$ follows by reflection.
\end{proof}

\begin{theorem}[Exact uniform closure error for an affine nominal actor]\label{thm:barrier}
For the filtered affine continuation above,
\begin{equation}\label{eq:floor}
\inf_{\sigma\in C(X_s,[0,1])}\sup_{x\in X_s}
\big[q_\beta(x,\sigma(x))-m_\beta(x)\big]=
c_\beta
=
\frac{1}{4(1+\beta)}
=
\frac{\delta_{\mathrm{tail}}}{1+\beta}.
%= c_\beta:=\frac{1}{4(1+\beta)}=\frac{\delta}{1+\beta}.
\end{equation}
The infimum is attained by the optimal first-stage policy $\sigma(x)=\clip(x,0,1)$.
\end{theorem}
\begin{proof}
At $x=-M$, $m_\beta(-M)=\beta M^2$. For any $u\ge1/2$,
\[
q_\beta(-M,u)-m_\beta(-M)
\ge\beta[(u+M)^2-M^2]\ge\beta M=1/4\ge c_\beta.
\]
By reflection, at $x=1+M$ all $u\le1/2$ have defect at least $1/4$. Therefore an actor with supremum defect strictly below $c_\beta$ would satisfy $\sigma(-M)<1/2$ and $\sigma(1+M)>1/2$. Continuity forces $\sigma(x_c)=1/2$ for some $x_c\in X_s$.

For $x\in[0,1]$, write $z=|x-1/2|$. Substitution in \eqref{eq:mexplicit} yields
\begin{equation}\label{eq:crossing}
q_\beta(x,1/2)-m_\beta(x)
=c_\beta+\frac{\beta}{1+\beta}z+\frac{\beta^2}{1+\beta}z^2\ge c_\beta.
\end{equation}
For $x\le0$ the same defect is $1/4+\beta(1/4-x)$, and for $x\ge1$ it is $1/4+\beta(x-3/4)$; both exceed $c_\beta$. This contradicts the assumed strict bound and proves the lower bound on the infimum.

For $\sigma(x)=\clip(x,0,1)$ the defect is zero outside $[0,1]$, while inside it equals
\[
\frac{\min\{x^2,(1-x)^2\}}{1+\beta}\le\frac{1}{4(1+\beta)}.
\]
Equality holds at $x=1/2$, proving attainment.
\end{proof}

If the optimal first-action selector is continuous,
the continuation-value error $\delta_{\mathrm{tail}}$
universally bounds the best uniform frozen defect from above.
The coefficient one is sharp; see Supporting Details,
Proposition~\changed{\ref{S-prop:sharp}}.

\begin{corollary}[An optimal simultaneous update can fail the frozen test]\label{cor:reject}
For $\beta=1/10$, $X_s=[-5/2,7/2]$, the minimum uniform defect is $5/22$. At $x=1/2$ the greedy actions are $1/22$ and $21/22$. No continuous actor can satisfy a uniform frozen greedy tolerance below $5/22$. Nevertheless, simultaneously replacing both nominal actors by $v_0(x)=x$, $v_1(z)=z$ gives the exact optimal policy at every state, with value $V_0^*$; it has zero cost for every initial state in $[0,1]$.
\end{corollary}
\begin{proof}
Substitute $\beta=1/10$ into the theorem and Lemma~\ref{lem:min}. The simultaneous update executes the optimal clipped-identity policies. Its first-stage frozen test still uses the old continuation, so it incurs the positive defect just computed.
\end{proof}

This result does not contradict the policy-improvement theorem. The frozen objective is evaluated against the old continuation, whereas the candidate may improve that continuation at the same time. It also does not identify a failure of every action correction: after the last-stage update $\pi_1(z)=\clip(z,0,1)$, the first-stage objective is simply $\beta(u-x)^2$, so the obstruction disappears. The difficulty concerns closure of continuous actors under the \emph{intermediate} frozen update.

\subsection{Uniform and weighted closure}
The scalar example also quantifies the regularity tradeoff in Theorem~\ref{thm:band}. For $\beta=1$ and the uniform probability measure on $[-1/4,5/4]$, the minimum weighted defect among $L$-Lipschitz actors, $L\ge1$, lies between $1/[384(L+1)]$ and $1/(72L-36)$, while the uniform floor stays $1/8$. The weighted infimum over all continuous feasible actors is zero and is not attained. The statement and derivation appear in Supporting Details, Section~\changed{\ref{S-sec:weighted}}. These claims use the declared measure, not an arbitrary occupancy distribution.

\subsection{A coupled family with genuinely state-dependent safety projection}\label{sec:coupled}
The next construction activates a next-state constraint rather than an actuator saturation. It also supplies a multidimensional application of the structural certificates. Define
\begin{equation}\label{eq:coupledmodel}
\begin{gathered}
A_0=\begin{pmatrix}1/2&1/4\\1/4&1/2\end{pmatrix},\quad B=I_2,\quad
W=\begin{pmatrix}1&1/2\\1/2&1\end{pmatrix},\quad P=\operatorname{diag}(2,1),\\
X_s=[0,1]^2,\quad U=[-3/5,4/5]^2,\quad T=2,\quad\phi=0,\\
\ell_0(x,u)=\|Ax+u-x\|_W^2,\qquad
\ell_1(x,u)=\|Ax+u-x\|^2,
\end{gathered}
\end{equation}
where $\|z\|_W^2=z^\top Wz$ and $A$ may be any matrix with
$\|A-A_0\|_\infty\le1/40$; this one displayed matrix norm is the maximum absolute row sum. All other norms retain the Euclidean convention. The feasible action fibers are
\begin{equation}\label{eq:coupledfibers}
\C_A(x)=U\cap([0,1]^2-Ax).
\end{equation}
They depend on both state components. Keeping $x^+=x$ uses $u^*(x)=(I-A)x$, which is feasible. It gives zero cost at both stages, so $V_0^*=V_1^*=0$ on $X_s$. The trajectory cost is strictly convex in $(u_0,u_1)$: in the increments $y-x$ and $z-y$ it has positive-definite blocks $W,I_2$, and the change from controls to increments is invertible.

Use the affine old nominal continuation $v_1(x)=(P-A)x$. Its filtered successor is
\begin{equation}\label{eq:coupledtail}
Ax+\pi_1(x)=(\clip(2x_1,0,1),x_2).
\end{equation}
To check this formula, at $A_0$ the required first input is $3x_1/2-x_2/4$ on $x_1\le1/2$, and $1-x_1/2-x_2/4$ on $x_1\ge1/2$; their ranges are $[-1/4,3/4]$ and $[1/4,3/4]$. The second input ranges in $[-1/4,1/2]$. Changing $A$ within the stated row-sum ball changes either input by at most $1/40$. Thus the successor obtained by projection onto $[0,1]^2$ still satisfies $U$, and is also the projection onto its intersection with $Ax+U$. At $x_1=1/2$, $x_1^+=1$ becomes active, while the corresponding input upper bound remains strictly inactive. Hence this is a state-constraint switch.

Write the first successor as $y=Ax+u\in\mathcal Y_A(x):=[0,1]^2\cap(Ax+U)$. The old frozen objective is
\begin{align}\label{eq:coupledq}
q_A(x,y)&=\|y-x\|_W^2+\min\{y_1^2,(1-y_1)^2\}\\
&=\frac34(y_1-x_1)^2+
\left(y_2-x_2+\frac12(y_1-x_1)\right)^2+
\min\{y_1^2,(1-y_1)^2\}.\nonumber
\end{align}
Although this expression is independent of $A$ in successor coordinates, its feasible fibers $\mathcal Y_A(x)$ are not. Continuous feasible input policies and successor policies correspond through $y(x)=Ax+\sigma(x)$.

\begin{theorem}[Exact obstruction for a moving-constraint family]\label{thm:coupled}
For every matrix $A$ in the ball above,
\begin{equation}\label{eq:coupledfloor}
\inf_{\substack{\sigma\text{ continuous}\\\sigma(x)\in\C_A(x)}}
\sup_{x\in X_s}
\left[q_A(x,Ax+\sigma(x))-\min_{y\in\mathcal Y_A(x)}q_A(x,y)\right]
=\frac17.
\end{equation}
The optimal policy $\sigma(x)=(I-A)x$ attains this floor. The same floor holds when the state domain is restricted to $D_0=[1/4,3/4]^2$.
\end{theorem}
\begin{proof}
Let $\lambda=3/4$. Dropping the square in \eqref{eq:coupledq} shows
$m_A(x):=\min_{\mathcal Y_A(x)}q_A(x,\cdot)\ge m_\lambda(x_1)$, where $m_\lambda$ is \eqref{eq:mexplicit}. On the path $x=(s,1/2)$, $0\le s\le1$, both branch minimizers
\[
y^-=(3s/7,\ 1/2+2s/7),\qquad
y^+=((3s+4)/7,\ 1/2+2(s-1)/7)
\]
are feasible for their respective action branches, and make that square zero. Indeed their input components at $A_0$ lie in $[-11/56,25/56]$ and $[-1/28,2/7]$, respectively across the two branches; the $1/40$ perturbation preserves all input bounds. Their successor components also belong to $[0,1]$. Thus $m_A(s,1/2)=m_\lambda(s)$.

For a continuous candidate successor, use separator $\psi(x,y)=y_1-1/2$. At $s=0$ a wrong-half action has defect at least $3/7$, and the reflected assertion holds at $s=1$. At a crossing $y_1=1/2$, dropping the square and applying \eqref{eq:crossing} gives defect at least $1/[4(1+\lambda)]=1/7$. Proposition~\ref{prop:path} proves the lower bound. For the optimal successor $y=x$, its defect is at most
$\min\{x_1^2,(1-x_1)^2\}-m_\lambda(x_1)\le1/7$.
Equality holds at $(1/2,1/2)$, proving the upper bound and attainment.

On $D_0$, both displayed branches remain feasible, with $1/2$ replaced by $x_2$ in their second components. Hence $m_A(x)=m_\lambda(x_1)$ throughout $D_0$. On the path from $(1/4,1/2)$ to $(3/4,1/2)$, wrong-half defects are at least $3/14$, while the crossing bound remains $1/7$. The same argument proves the restricted-domain assertion.
\end{proof}

Exact branch input ranges and model margins are recorded in Supporting Details, Section~\changed{\ref{S-sup:branchmargins}}. At the central state the two greedy successors are $(3/14,9/14)$ and $(11/14,5/14)$, with frozen value $3/28$. Simultaneously replacing both nominal policies by $(I-A)x$ gives zero actual cost, although the old frozen test still has uniform defect $1/7$. \changed{The optimal affine nominal controller therefore lies in the actor class, yet every continuous feasible frozen update incurs a positive defect. The floor holds on the positive-volume band and across the model neighborhood, rather than at an isolated state or model. The proof uses a scalar separator and a completed square; the result concerns uniform improvement closure, not a failure of feasible interpolation.}

\begin{corollary}[Weighted concentration in the coupled family]\label{cor:coupledweighted}
On $D_0$, let $\nu$ be uniform probability measure and measure the Lipschitz constant of the successor policy. Then $R_L=\Theta(L^{-1})$ as $L\to\infty$. In particular, for every integer $p\ge1$, there is a feasible continuous successor policy with Lipschitz constant at most $L_p=2p+2$, uniform defect $1/7$ and weighted defect exactly $1/(21p)$.
\end{corollary}
\begin{proof}
In the coordinates $(x_2,s=x_1-1/2)$, $D_0$ is a switch band with $r=1/4$, $|Y|=1/2$ and density four. The two displayed affine branches are feasible on the whole band, with a common finite Lipschitz bound and separation $2\sqrt5/7$. The separator argument applies on every transverse path. Theorem~\ref{thm:band} therefore gives the claimed order. For an explicit rational construction, blend the two branches linearly across $|s|\le w_p=1/(4p)$ and use the appropriate branch outside. In the band its successor Jacobian is
\[
\begin{pmatrix}(8p+3)/7&0\\(2-4p)/7&1\end{pmatrix}.
\]
Its squared Frobenius norm is $(80p^2+32p+62)/49\le(2p+2)^2$, which also bounds the squared operator norm; outside, the affine branches satisfy the same bound. The squared term in \eqref{eq:coupledq} vanishes throughout this blend. Its defect is $\frac17(1-|s|/w_p)^2$ in the band and zero outside. Integration against density four over the other coordinate's length $1/2$ gives $4w_p/21=1/(21p)$. The uniform maximum is $1/7$.
\end{proof}

For input-policy regularity, $u(x)=y(x)-Ax$ adds at most $\|A\|$ to the Lipschitz bound, preserving the inverse-order conclusion. These local weighted statements use the declared measure on $D_0$, not an unspecified occupancy distribution.

\section{Constructive transfer to a feasible continuous actor}\label{sec:transfer}
The construction uses a conforming simplicial triangulation $\mathcal T_k$ of $X_s$. Its diameter is $h_k=\max_{S\in\mathcal T_k}\operatorname{diam}(S)$; all vertices, including boundary vertices, are included. Each stage has a label at every vertex. Refinement may increase the actor dimension. A fixed-size neural actor with unverified regression error is not covered.

\subsection{Optimal convexity and a computable modulus}
The positive construction uses convexity of the optimal action value, even when the frozen current-policy objective is nonconvex.

\begin{lemma}\label{lem:convex}
Each $V_t^*$ is convex, and $Q_t^*$ is jointly convex on $\mathcal H$. Each $V_t^*$ is Lipschitz on $X_s$, with a finite constant $L_t^*$ that can be upper-bounded from the problem data.
\end{lemma}
\begin{proof}
For any two initial states, take optimal feasible trajectories and form their componentwise convex combination. Linearity preserves the dynamics, convex constraints preserve feasibility, and convex costs give the convexity inequality for $V_t^*$. Backward induction, or composition with the affine transition in \eqref{eq:values}, gives joint convexity of $Q_t^*$.

For Lipschitz continuity, condense all $T-t$ controls into $z$ and write the feasible set as
\[
P_t(x)=\{z:M_tz\le r_t+E_tx\}.
\]
It is nonempty for every $x\in X_s$ and contained in the compact product $U^{T-t}$. The fixed-matrix Hoffman bound \cite{hoffman} gives
\begin{equation}\label{eq:hoffman}
\begin{aligned}
\operatorname{dist}(z,P_t(x'))
&\le H_t\bigl\lVert(M_tz-r_t-E_tx')_+\bigr\rVert\\
&\le H_t\lVert E_t\rVert\lVert x-x'\rVert,
\qquad z\in P_t(x).
\end{aligned}
\end{equation}
Let $f_t(x,z)$ be the condensed quadratic cost. On the compact product $X_s\times U^{T-t}$, choose bounds $L_{x,t}$ and $L_{z,t}$ on its partial gradient norms. If $z$ is optimal at $x$, \eqref{eq:hoffman} supplies a feasible $z'$ at $x'$ with the stated distance. Then
\[
V_t^*(x')-V_t^*(x)\le f_t(x',z')-f_t(x,z)
\le(L_{x,t}+L_{z,t}H_t\norm{E_t})\norm{x-x'}.
\]
Reverse the roles of $x,x'$ to obtain
\begin{equation}\label{eq:optimalLip}
L_t^*\le L_{x,t}+L_{z,t}H_t\norm{E_t}.
\end{equation}
Supporting Details, Section~\ref{S-app:constants}, gives a finite, conservative way to compute these constants without identifying a persistent active set.
\end{proof}

\begin{remark}
If the condensed trajectory cost is strictly convex in $z$, its optimizer is unique and continuous in $x$. To see this, take $x_i\to x$ and a convergent subsequence of their optimizers (compactness). Feasible-set continuity from \eqref{eq:hoffman} allows comparison with a feasible sequence approaching any optimizer at $x$. Continuity of $f_t$ shows the limit is optimal at $x$; uniqueness identifies it. Every subsequence limit agrees, proving continuity, including at the boundary. Thus Proposition~\changed{\ref{S-prop:sharp}}'s continuous-selector premise holds in this important subclass. The positive theorem below does not need uniqueness or a continuous greedy selector.
\end{remark}

\subsection{The three computational errors at a node}\label{sec:errors}
Before interpolating the actor, we combine the evaluation, action-solve and label-transfer errors into one validated nodal tolerance.

At vertex $x_i$ and stage $t$, evaluate the old feasible policy $\pi^k$. Suppose a critic satisfies
\begin{equation}\label{eq:critic}
|\widehat Q_{k,t}(x_i,u)-Q_t^{\pi^k}(x_i,u)|\le c_{k,t}
\quad\text{for every }u\in\C(x_i).
\end{equation}
A global action solve returns a feasible target $y_i$ such that
\begin{equation}\label{eq:solver}
\widehat Q_{k,t}(x_i,y_i)\le\inf_{u\in\C(x_i)}\widehat Q_{k,t}(x_i,u)+s_{k,t}.
\end{equation}
The label actually stored is $z_i\in\C(x_i)$. To account for actor training or quantization, suppose a command $w_i$ satisfies $\norm{w_i-y_i}\le a_{k,t}$. Its feasible approximate projection $z_i$ obeys
\begin{equation}\label{eq:filtererr}
\tfrac12\norm{z_i-w_i}^2\le\tfrac12\norm{F(x_i,w_i)-w_i}^2+f_{k,t}.
\end{equation}
All constants are nonnegative bounds holding at every node. Let $\omega_{k,t}$ be a uniform action modulus of continuity of the true $Q_t^{\pi^k}$ at these nodes. With finite PWA actors and quadratic costs it can be chosen $\omega(\rho)=L^Q_{k,t}\rho$ for a finite, possibly large, constant. No bound uniform in $k$ is assumed.

\begin{lemma}[Nodal error accounting]\label{lem:nodal}
Equations~\eqref{eq:critic}--\eqref{eq:filtererr} imply
\begin{align}\label{eq:nodal}
Q_t^{\pi^k}(x_i,z_i)&\le m_t^{\pi^k}(x_i)+\varepsilon_{k,t},\\
\varepsilon_{k,t}&=2c_{k,t}+s_{k,t}+
\omega_{k,t}\big(a_{k,t}+\sqrt{2f_{k,t}}\big).\nonumber
\end{align}
The actor term can be set to zero by using the computed feasible targets as the interpolation labels. For convergence, the complete $\varepsilon_{k,t}$ must vanish. Separate decay of $a_{k,t}$ and $f_{k,t}$ is insufficient if the old-policy modulus $\omega_{k,t}$ grows too fast.
\end{lemma}
\begin{proof}
The two critic evaluations and \eqref{eq:solver} give
$Q_t^{\pi^k}(x_i,y_i)\le m_t^{\pi^k}(x_i)+2c_{k,t}+s_{k,t}$; an approximate minimizer can be used if the critic infimum is not attained. Projection optimality and the strong convexity of $\tfrac12\norm{z-w_i}^2$ on $\C(x_i)$ give $\norm{z_i-F(x_i,w_i)}\le\sqrt{2f_{k,t}}$. Nonexpansiveness of projection for the same fixed set and $F(x_i,y_i)=y_i$ give
$\norm{F(x_i,w_i)-y_i}\le a_{k,t}$. The triangle inequality and the modulus prove \eqref{eq:nodal}.
\end{proof}

The critic bound is a value-error bound over the feasible action set at each training state, not an average fitting loss. We neither require nor use critic derivatives. An accurate derivative in one smooth branch cannot certify the global minimum of a nonconvex frozen objective. If a gradient-based solver is used, it must still supply \eqref{eq:solver} or an independently checked true nodal bound. A local stationarity tolerance alone is insufficient. For known models, exact rollout evaluation permits $c=0$. In the reference implementation, labels are used directly, so $a=f=0$ and global branch minimization gives $s=0$.

\subsection{Barycentric deployment}
The nodal tolerances now enter an actor defined throughout the state domain, where feasibility and value transfer can be proved together.

If $x$ belongs to a simplex with vertices $x_{i_0},\ldots,x_{i_d}$ and barycentric coordinates $\lambda_j(x)$, define
\begin{equation}\label{eq:actor}
\pi_t^{k+1}(x)=\sum_{j=0}^d\lambda_j(x)z_{i_j},\qquad
\lambda_j\ge0,\quad\sum_j\lambda_j=1,\quad x=\sum_j\lambda_jx_{i_j}.
\end{equation}
Shared vertex labels make the actor continuous on shared faces. Convexity of $\mathcal H$ implies $(x,\pi_t^{k+1}(x))\in\mathcal H$ for every $x$. 
More explicitly, feasibility of the labels gives
\[
H_s(Ax+B\pi_t^{k+1}(x))=\sum_j\lambda_jH_s(Ax_{i_j}+Bz_{i_j})\le h_s,
\qquad H_u\pi_t^{k+1}(x)\le h_u.
\]
This calculation includes active next-state constraints whose action bounds vary with $x$.

Thus it is a continuous feasible PWA actor; an exact runtime filter is the identity on it. Filter interventions may be zero at deployment because safety has already been imposed in the actor construction. This is a consequence of the design, not an empirical claim that filtering arbitrary actors is unnecessary.

Set
\begin{equation}\label{eq:errorD}
d_{k,t}=\sup_{x\in X_s}(V_t^{\pi^k}(x)-V_t^*(x)),\quad d_{k,T}=0,
\qquad e_{k,t}=L_t^*h_k+\varepsilon_{k,t}.
\end{equation}
These errors are nonnegative. Their definition is for analysis; the algorithm does not need access to the unknown optimal value.

\begin{theorem}[Constructive actor transfer and value recursion]\label{thm:transfer}
Start from any continuous feasible finite PWA policy. At sweep $k$, compute all stage labels against the old policy $\pi^k$ so that \eqref{eq:nodal} holds, and deploy \eqref{eq:actor} simultaneously. Then feasibility and safety hold at every sweep, and
\begin{align}\label{eq:Qstartransfer}
0\le Q_t^*(x,\pi_t^{k+1}(x))-V_t^*(x)&\le e_{k,t}+d_{k,t+1},\\
\sup_x b_t(\pi^{k+1}\mid\pi^k;x)&\le e_{k,t}+2d_{k,t+1},\label{eq:frozentransfer}\\
d_{k+1,t}&\le e_{k,t}+d_{k,t+1}+d_{k+1,t+1}.\label{eq:recursion}
\end{align}
If $h_k\to0$ and $\varepsilon_{k,t}\to0$ for each stage, then $d_{k,t}\to0$ for every $t$. No assumption of smooth $Q_t^{\pi^k}$, a continuous exact greedy selector, or eventual active-set identification is required.
\end{theorem}
\begin{proof}
Feasibility follows from convexity of $\mathcal H$ as above, and invariance then gives safety. Write $h_{k,t+1}=V_{t+1}^{\pi^k}-V_{t+1}^*$, so $0\le h_{k,t+1}\le d_{k,t+1}$ and
$Q_t^{\pi^k}=Q_t^*+h_{k,t+1}\circ(Ax+Bu)$. At each vertex, \eqref{eq:nodal} implies
\begin{align*}
Q_t^*(x_i,z_i)
&\le Q_t^{\pi^k}(x_i,z_i)
\le m_t^{\pi^k}(x_i)+\varepsilon_{k,t}\\
&\le V_t^*(x_i)+d_{k,t+1}+\varepsilon_{k,t}.
\end{align*}
The last inequality follows by testing an optimal first action for the true problem in the old frozen objective. Joint convexity of $Q_t^*$ and \eqref{eq:actor} give
\[
Q_t^*(x,\pi_t^{k+1}(x))
\le\sum_j\lambda_j V_t^*(x_{i_j})+d_{k,t+1}+\varepsilon_{k,t}.
\]
The Lipschitz bound and $\norm{x_{i_j}-x}\le h_k$ bound the sum by $V_t^*(x)+L_t^*h_k$. Nonnegativity follows from the Bellman minimum, proving \eqref{eq:Qstartransfer}.

For the old-continuation defect, use $m_t^{\pi^k}\ge V_t^*$ and add $h_{k,t+1}$ at the candidate's successor, bounded by another $d_{k,t+1}$. This proves \eqref{eq:frozentransfer}. For the actually updated policy, add instead $h_{k+1,t+1}$ to \eqref{eq:Qstartransfer} and take the supremum, obtaining \eqref{eq:recursion}. These two additions are different; conflating them would repeat the transfer gap.

At stage $T-1$, \eqref{eq:recursion} gives $d_{k+1,T-1}\le e_{k,T-1}\to0$. If convergence holds at $t+1$, its old and new errors on the right of \eqref{eq:recursion} both tend to zero. Backward induction proves the assertion at every stage. This argument uses finitely many time stages, not any control of the number of active-set changes.
\end{proof}

The theorem allows discontinuous intermediate \emph{greedy target selections} from node to node. It never asserts that the full greedy mapping can be uniformly approximated by a continuous actor. The unavoidable old-tail term is retained explicitly in \eqref{eq:frozentransfer}. Theorem~\ref{thm:barrier} shows why this matters.

\subsection{Finite accuracy and a terminating mathematical algorithm}
The preceding recursion also yields a finite-accuracy construction once the data and global action solves admit certificates.

A finite triangulation with arbitrarily small diameter exists for a compact polytope. A feasible initial PWA actor can itself be constructed by choosing any feasible action at its finitely many vertices and interpolating. In particular, invariance of a proposed polytope $X_s$ can be checked by solving a feasibility LP at each of its vertices: convex combinations of the certified state--action pairs cover $X_s$. Therefore initial actor existence need not be assumed as a separate learning property.

\begin{theorem}[Finite-accuracy construction]\label{thm:finite}
Suppose $e_{k,t}\le e$ for all stages and sweeps. After $K\ge T$ simultaneous sweeps,
\begin{equation}\label{eq:finite}
d_{K,t}\le(2^{T-t}-1)e.
\end{equation}
For the terminating implementation claim, assume rational model, cost, constraint and initial-mesh data, rational initial labels, and exact rational certificates for branch quadratic programs (QPs) or a certified global oracle with the declared tolerances. For every prescribed rational $\tau>0$, finite PWA actors with $d_{T,0}\le\tau$ can then be constructed by taking
\begin{equation}\label{eq:choose}
e=\frac{\tau}{2^T-1},\qquad
L_t^*h+\varepsilon_{k,t}\le e,
\end{equation}
and carrying out $T$ simultaneous sweeps with globally certified nodal action solves. With exact rollout evaluation and direct interpolation of labels, $c=a=f=0$; it suffices to choose $L_t^*h\le e/2$ and action accuracy $s\le e/2$.
\end{theorem}
\begin{proof}
Let $d^k=(d_{k,0},\ldots,d_{k,T-1})^\top$ and let $S$ be the upper-shift matrix, $(Sd)_t=d_{t+1}$, with $d_T=0$. Equation~\eqref{eq:recursion}, rearranged by backward substitution in the new-time index, gives
\[
d^{k+1}\le R_{\mathrm{err}}d^k+Ne^k,\qquad N=(I-S)^{-1},\quad R_{\mathrm{err}}=NS.
\]
All matrices are entrywise nonnegative. Since $R_{\mathrm{err}}=S+\cdots+S^{T-1}$, $R_{\mathrm{err}}^T=0$. Hence the initial-policy error vanishes from the bound after $T$ sweeps. For $K\ge T$ and $e^k\le e\mathbf1$,
\[
d^K\le e\sum_{i=0}^{T-1}R_{\mathrm{err}}^iN\mathbf1
=e(I-2S)^{-1}\mathbf1.
\]
The equality follows from $I-R_{\mathrm{err}}=N(I-2S)$ and nilpotence, or by multiplying the finite geometric series. Component $t$ of the last vector is $e\sum_{j=0}^{T-t-1}2^j=(2^{T-t}-1)e$. This proves \eqref{eq:finite} and \eqref{eq:choose}.

It remains to justify that the stipulated finite solves exist, rather than assuming a trainable actor meets an infinite constraint. A finite continuous PWA policy has finitely many affine rollout signatures over a finite horizon. At fixed $x_i$, the feasible initial actions for each signature form a compact polytope after intersecting all branch inequalities. Along that signature, states and future actions are affine in the initial action, so the cost is a convex quadratic. Enumerating the nonempty signature polytopes and solving their convex QPs computes the global minimum. Boundaries agree by continuity; no differentiability at them is used. Finite tolerance certificates may equivalently be obtained by convergent global bounding. Every new interpolated actor again has finitely many pieces. There are finitely many nodes, stages and sweeps, so the construction terminates for positive accuracy. This is a finite mathematical procedure, not a polynomial-time complexity claim.
\end{proof}

The construction is: freeze the old policy; solve every stage--vertex action problem with a validated nodal tolerance; interpolate feasible labels; deploy all stages simultaneously; and refine as the mesh and total nodal errors vanish.

For a shape-regular family of meshes in relative dimension $d$, the number of vertices can be $O(h^{-d})$. The method then uses $T^2 O(h^{-d})$ nodal action-oracle calls for $T$ sweeps. A single call can involve very many rollout signatures, and the conservative tolerance in \eqref{eq:choose} deteriorates exponentially with $T$. These limitations preclude a claim of a scalable replacement for convex MPC.

\begin{corollary}[Backward ordering]\label{cor:backward}
Compute stages once in the order $T-1,T-2,\ldots,0$, using the already constructed new tail when solving each nodal problem. If that stage has interpolation/nodal error $e_t$, the resulting policy obeys
\begin{equation}\label{eq:backward}
d_t\le e_t+2d_{t+1}\le\sum_{j=t}^{T-1}2^{j-t}e_j.
\end{equation}
Thus one backward pass suffices for the same finite value-accuracy bound with suitable local accuracies.
\end{corollary}
\begin{proof}
Repeat the proof of \eqref{eq:Qstartransfer} with the already updated tail. Its error contributes once in the nodal comparison and once in the executed value, giving $d_t\le e_t+2d_{t+1}$. Backward substitution proves the sum.
\end{proof}
The factor two results from two separate comparisons with
the optimal continuation: one in the nodal improvement
estimate and one in the executed policy value.
The resulting horizon dependence is a sufficient bound
from this argument; its worst-case sharpness is not established.

Backward ordering is approximate dynamic programming, not a new algorithmic principle. In the obstruction example, labels at the endpoints of $X_s$ and at the two saturation breakpoints $0,1$ recover the exact clipped-affine optimum by this ordering. Simultaneous sweeps are retained because they describe the policy-improvement architecture under investigation.

\section{Uncertain dynamics, robust transfer and repeated deployment}\label{sec:robust}
The finite-horizon convergence result concerns the declared deterministic model. For repeated deployment with model error, both the admissible actions and the performance benchmark must be specified again. We use a compact polytope
$\mathcal M=\operatorname{co}\{(A_j,B_j):1\le j\le N_M\}$ and a compact disturbance polytope $\mathcal W$ containing zero:
\begin{equation}\label{eq:uncertain}
x^+=Ax+Bu+w,\qquad (A,B)\in\mathcal M,\quad w\in\mathcal W.
\end{equation}
The true matrices may be unknown. Their membership in $\mathcal M$ and the disturbance bound are required; an unconstrained unknown plant is outside this model. State measurements during deployment are exact. The robust action set is
\begin{equation}\label{eq:robustC}
\C_R(x)=\{u\in U:A_jx+B_ju+w_v\in X_s\quad\forall j,v\},
\end{equation}
where $w_v$ ranges over the vertices of $\mathcal W$. Assume it is nonempty on $X_s$. Since the constraints are affine in $(A,B,w)$ for fixed $(x,u)$, vertex inequalities certify the full uncertainty sets. The joint graph remains a convex polytope. Consequently robust nodal feasibility transfers by barycentric interpolation on any conforming mesh.

Robust safety filtering and robust explicit MPC already provide invariance and stability mechanisms \cite{ didier, rubagotti,wabersich}. We use those established ideas to distinguish two questions: robust finite-horizon value transfer, and the additional contraction certificate needed when the first-stage actor is repeatedly deployed. Neither question is settled by a nominal convergence theorem alone.

\subsection{A minimax value recursion with an explicit restriction price}
We first extend the value comparison to an adversarial uncertainty benchmark, keeping the cost of additional action restrictions explicit.

Define robust policy values and optimal values by
\begin{align}\label{eq:robustBellman}
V_{R,T}^{\pi}=V_{R,T}^*&=\phi,\\
Q_{R,t}^{\pi}(x,u)&=\ell_t(x,u)+\sup_{(A,B)\in\mathcal M,\,w\in\mathcal W}
 V_{R,t+1}^{\pi}(Ax+Bu+w),\nonumber\\
V_{R,t}^{\pi}(x)&=Q_{R,t}^{\pi}(x,\pi_t(x)),\qquad
V_{R,t}^*(x)=\min_{u\in\C_R(x)}Q_{R,t}^*(x,u).\nonumber
\end{align}
The adversary can choose a model and disturbance at every stage after observing the action. This rectangular uncertainty benchmark also upper-bounds a fixed unknown plant; it is not the Bayesian or fixed-parameter optimum.

\begin{theorem}[Robust transfer with restricted nodal improvement]\label{thm:robusttransfer}
Let the costs satisfy the convexity assumptions of Section~2, and use a fixed robust invariant polytope $X_s$ and a fixed $\mathcal M,\mathcal W$. Start from a continuous robustly feasible finite PWA policy. Put
$d^R_{k,t}=\sup_{X_s}(V_{R,t}^{\pi^k}-V_{R,t}^*)$, $d^R_{k,T}=0$.
At each vertex suppose a robustly feasible stored label satisfies
\[
Q_{R,t}^{\pi^k}(x_i,z_i)\le\min_{u\in\C_R(x_i)}Q_{R,t}^{\pi^k}(x_i,u)
+\varepsilon^R_{k,t}+\kappa_{k,t},
\]
where both bounds are uniform over vertices. Here $\kappa$ may account for restricting a nodal solve to a smaller stabilizing action set. Then $V_{R,t}^*$ is convex and Lipschitz, with some finite constant $L^R_t$, and the interpolants satisfy
\begin{align}\label{eq:robustrecursion}
\sup_x b^R_t(\pi^{k+1}\mid\pi^k;x)&\le E_{k,t}+2d^R_{k,t+1},\\
d^R_{k+1,t}&\le E_{k,t}+d^R_{k,t+1}+d^R_{k+1,t+1},\qquad
E_{k,t}=L^R_th_k+\varepsilon^R_{k,t}+\kappa_{k,t}.\nonumber
\end{align}
Here $b^R$ is the robust frozen defect defined as in \eqref{eq:defects}. If $E_{k,t}\to0$, robust value convergence follows. If $E_{k,t}\le E$, $K\ge T$ gives
$d^R_{K,t}\le(2^{T-t}-1)E$.
\end{theorem}
\begin{proof}
Backward induction gives convexity of $Q_{R,t}^*$: it is a convex stage cost plus a supremum of convex functions composed with affine maps. Minimization over the joint convex feasible graph gives convexity of $V_{R,t}^*$.
For Lipschitz continuity write $\C_R(x)=\{u:Gu\le g+Ex\}$. The fixed-matrix Hoffman bound supplies feasible $u'$ at $x'$ with
$\|u-u'\|\le H\|E\|\|x-x'\|$. If the partial Lipschitz constants of $\ell_t$ are $\ell_{x,t},\ell_{u,t}$, and $L^R_{t+1}$ is finite, then
\[
L^R_t\le\ell_{x,t}+\overline A L^R_{t+1}
+(\ell_{u,t}+\overline B L^R_{t+1})H\|E\|,
\quad \overline A=\max_j\|A_j\|,\quad\overline B=\max_j\|B_j\|.
\]
This follows by comparing identical uncertainty realizations at the two feasible pairs, then reversing the comparison. The terminal quadratic is Lipschitz on $X_s$, starting the induction.

For any feasible $\pi$, $0\le V_R^\pi-V_R^*\le d$ implies
$0\le Q_R^\pi-Q_R^*\le d$ at the preceding stage, since two suprema differ by at most the uniform difference of their integrands. The nodal inequality therefore gives
$Q_{R,t}^*(x_i,z_i)\le V_{R,t}^*(x_i)+d^R_{k,t+1}+\varepsilon^R_{k,t}+\kappa_{k,t}$.
Jensen's inequality and the Lipschitz bound transfer this inequality to every simplex. Adding either the old or new robust continuation error proves \eqref{eq:robustrecursion}. Backward induction and the same nonnegative nilpotent recursion as in Theorem~\ref{thm:finite} prove the two final assertions.
\end{proof}

The value guarantee requires validated \emph{global minimax} nodal bounds. Supremizing a frozen nonconvex $Q^\pi$ only at the original uncertainty vertices can miss an interior worst case. The vertex reduction is valid for robust feasibility and for convex optimal continuation values; it is not an unrestricted frozen-policy solver. The known-model branch-QP procedure is therefore not asserted to certify every robust minimax solve. If labels minimize over $\C_\alpha(x_i)\subseteq\C_R(x_i)$, a valid restriction price is
\[
\kappa_{k,t}=\max_i\left[
\min_{\C_\alpha(x_i)}Q_{R,t}^{\pi^k}(x_i,\cdot)
-\min_{\C_R(x_i)}Q_{R,t}^{\pi^k}(x_i,\cdot)\right].
\]
A fixed positive price yields an accuracy neighborhood rather than unrestricted robust optimality. The numerical contraction experiment below certifies its labels geometrically; it does not claim to solve these minimax improvement problems.

\subsection{Nested robust fibers preserve a quantified obstruction}
Robustification changes both the objective and its admissible actions; the next bound tracks their effect on the continuous-policy floor.

\begin{proposition}[Nested-fiber obstruction bound]\label{prop:nested}
Let $\C_R(x)\subseteq\C_0(x)$ be nonempty compact fibers, and let both continuous feasible policy classes be nonempty. Suppose
$\sup_x d_{\rm H}(\C_R(x),\C_0(x))\le\eta_C$.
Let $q_0$ be $L_u$-Lipschitz within each $\C_0(x)$ and
$|q_R-q_0|\le\eta_Q$ on the robust graph. For the closure floors defined in Section~\ref{sec:structural},
\begin{equation}\label{eq:nestedfloor}
\mathfrak c(q_R,\C_R)\ge
\max\{0,\mathfrak c(q_0,\C_0)-2\eta_Q-L_u\eta_C\}.
\end{equation}
\end{proposition}
\begin{proof}
For a $q_0$ minimizer choose a nearest point in $\C_R(x)$. The distance bound gives
$m_R(x)\le m_0(x)+L_u\eta_C+\eta_Q$.
At any robustly feasible action, $q_R\ge q_0-\eta_Q$, hence
$b_R(x,u)\ge b_0(x,u)-2\eta_Q-L_u\eta_C$.
Take a supremum and then an infimum over robust continuous policies. Their class is a subset of the nominal class, so its nominal infimum is at least $\mathfrak c(q_0,\C_0)$. Nonnegativity completes the bound.
\end{proof}
This result needs no ambient extension of either objective outside the relevant feasible graph. For a common old policy, a reference model $(A_0,B_0)\in\mathcal M$ and
$\Delta=\sup\|(A-A_0)x+(B-B_0)u+w\|$, where the supremum is over the robust feasible graph and the declared uncertainty sets, a sufficient frozen-value bound is
\[
\eta_{Q,t}\le\sum_{j=t}^{T-1}L_{j+1}^{\pi,0}\Delta,
\]
where $L_{j+1}^{\pi,0}$ is a nominal continuation-value Lipschitz constant on $X_s$. Indeed $D_T=0$ and
$D_t\le D_{t+1}+L_{t+1}^{\pi,0}\Delta$ bound robust-minus-nominal policy values; the same comparison bounds the preceding action values on $\C_R$. Both nominal and robust successors must remain in $X_s$. A bounded model error alone does not imply a small $\eta_C$ or common feasibility.

An exact minimax action-cost example and its branch calculations are given in Supporting Details, Section~\changed{\ref{S-sup:minimaxexample}}.
\subsection{Cone-compatible interpolation gives repeated-deployment stability}
Value accuracy alone does not certify repeated first-stage deployment, so we impose a separate contraction condition on the actor.

For a direct stability certificate use $V(x)=\|x\|_\infty$, $X_s=\{V\le1\}$ and $\|w\|_\infty\le\delta$. Let $0<\alpha<1$ with $\alpha+\delta\le1$, and define
\begin{equation}\label{eq:contractC}
\C_\alpha(x)=\{u\in U: \|A_jx+B_ju\|_\infty\le\alpha V(x)\ \forall j\}.
\end{equation}
A sufficient nonemptiness certificate is a matrix $K$ with $KX_s\subseteq U$ and
$\max_j\|A_j+B_jK\|_\infty\le\alpha$. Unlike \eqref{eq:robustC}, the graph of \eqref{eq:contractC} need not be convex across different linearity cones of $V$.

\begin{theorem}[Nodal contraction under uncertain receding-horizon deployment]\label{thm:ISS}
Let a conforming mesh of $X_s$ have each simplex contained in a region where $V$ is affine. At each shared vertex choose one label $z_i\in\C_\alpha(x_i)$, and let $\pi$ be the continuous interpolant. Then $\pi(x)\in U$ and
\begin{equation}\label{eq:contraction}
\sup_{(A,B)\in\mathcal M}\|Ax+B\pi(x)\|_\infty\le\alpha V(x).
\end{equation}
Consequently any sequence of actors satisfying these same certificates, including repeatedly deployed first-stage actors, is robustly feasible at every step, and
\begin{equation}\label{eq:ISS}
V(x_t)\le\alpha^tV(x_0)+\frac{1-\alpha^t}{1-\alpha}\delta.
\end{equation}
This is an input-to-state stability (ISS) bound on $X_s$. If $w_t=0$, the origin is exponentially stable; for persistent bounded disturbance the ultimate radius is $\delta/(1-\alpha)$.
\end{theorem}
\begin{proof}
Fix a simplex and a model vertex. Convexity of the norm gives
\[
\|A_jx+B_j\pi(x)\|_\infty
\le\sum_i\lambda_i\|A_jx_i+B_jz_i\|_\infty
\le\alpha\sum_i\lambda_iV(x_i)=\alpha V(x).
\]
The final equality uses the mesh condition. Convex combinations of model vertices preserve this inequality, and convexity of $U$ preserves the input constraint. Adding $w$ gives $V(x^+)\le\alpha V(x)+\delta\le1$. Induction proves invariance and nonemptiness of the next action choice. Iterating the scalar inequality proves \eqref{eq:ISS}, uniformly over actor and model switching. With zero disturbance, this geometric decay also gives Lyapunov stability of the origin.
\end{proof}
This certificate is independent of the nominal horizon and terminal penalty: stability is imposed explicitly on the deployed feedback, rather than inferred from a finite-horizon optimum. Labels may come from a projected MPC command or any proposal. Robust finite-horizon convergence additionally requires the nodal bounds of Theorem~\ref{thm:robusttransfer}.

The mesh condition is essential. In one dimension let $A=0$, $B=1$, $U=[-1,1]$ and use a single interval with vertices $-1,1$. Both labels $z_-=z_+=\alpha$ pass the nodal contraction test, but their interpolant gives $V(x^+)=\alpha$ at $x=0$, violating $\alpha V(0)=0$. Inserting the origin and using sign-compatible intervals removes this failure. Vertex-based feedback and polyhedral Lyapunov constructions
have a long history in constrained and robust control
\cite{GutmanCwikel1986,Blanchini1995,BlanchiniMiani2015}.
Theorem~\ref{thm:ISS} applies these principles to the deployed actor:
the mesh respects the linearity cones of the prescribed norm,
and shared labels satisfy common model-vertex inequalities.
These conditions provide the finite contraction certificate
required by the actor construction.

If an input-feasible implementation has $\|\widetilde\pi-\pi\|_\infty\le\rho$, put $\overline b=\max_j\|B_j\|_\infty$. Replacing $\delta$ in \eqref{eq:ISS} by $\delta+\overline b\rho$ preserves invariance when $\alpha+\delta+\overline b\rho\le1$. For relative error $\|\widetilde\pi(x)-\pi(x)\|_\infty\le\rho V(x)$, set $\alpha_\rho=\alpha+\overline b\rho$. The ISS estimate uses $\alpha_\rho<1$, and invariance of $X_s$ additionally requires $\alpha_\rho+\delta\le1$. The input-feasibility premise remains necessary in both cases. The latter condition cannot be omitted: with $A=0$, $B=1$, $\pi(x)=.8x$, relative error $.1x$ and disturbance $.2$, the input-feasible action at $x=1$ is $.9$, but the next state is $1.1$ even though $\alpha_\rho=.9<1$.

A parameter polytope may be refined using bounded-residual transition data while preserving true-model containment. A common backup and contraction factor retain the deployment certificate across nested model sets; the construction and identification assumptions are stated in Supporting Details, Section~\changed{\ref{S-sup:membership}}.

\section{Performance implications}\label{sec:performance}
The value recursion concerns the updated continuation. Its connection with actual cost follows from the standard finite-horizon telescoping identity: for feasible $\pi,\sigma$ and the trajectory generated by $\sigma$,
\begin{equation}\label{eq:performance}
V_t^\sigma(x)-V_t^\pi(x)=\sum_{j=t}^{T-1}
\big[Q_j^\pi(x_j^\sigma,\sigma_j(x_j^\sigma))-V_j^\pi(x_j^\sigma)\big].
\end{equation}
The bracket is $b_j(\sigma\mid\pi;x_j^\sigma)-g_j^\pi(x_j^\sigma)$. Thus a transfer certificate implies strict cost improvement when the accumulated old self-defect exceeds the accumulated transfer errors. Monotone improvement at every sweep is not required for uniform value convergence. Runtime perturbation, self-defect and curvature-based policy-distance consequences are proved in Supporting Details, Section~\changed{\ref{S-sup:performance}}.

\section{Computational evidence}\label{sec:experiments}
The experiments separate structural obstruction, continuation ordering, certified minimax solves and robust deployment. Exact rational certificates support the analytic mechanisms; floating-point benchmarks quantify software cost and approximation loss. Supporting Details, Section~\changed{\ref{S-sup:experiments}}, contains the complete scalar experiments, parameter settings, timing scopes, reference construction and validation protocols.

\subsection{Moving constraints and update ordering}
For the coupled system \eqref{eq:coupledmodel}, the initial first-stage policy is the state-aware projection of $(1,1)^\top$ and the old continuation is \eqref{eq:coupledtail}. The safety filter switches from actuator-bound activity to a next-state constraint on an actual initial trajectory. Exact branch-QP regions and polygon quadratic extrema certify losses over the entire state square.
\begin{table}[tbp]\centering\small
\caption{First simultaneous sweep in the coupled example. Values are exact all-state maxima; the last column uses the original continuation.}\label{tab:coupled}
\begin{tabular}{@{}rrr@{}}\toprule
Mesh & Actual value loss & Original-tail defect\\\midrule
$3\times3$ & $3/49$ & $28/121$\\
$5\times5$ & $3/49$ & $484/2527$\\
$9\times9$ & $3/49$ & $1444/8575$\\\bottomrule
\end{tabular}
\end{table}
The first sweep makes the last-stage actor optimal while its first-stage labels still use the old tail. A second simultaneous sweep, one backward pass or direct optimal-QP labels gives zero actual value loss. All these optimal actors nevertheless retain original-tail defect $1/7$, demonstrating why frozen certification and updated-policy quality are different quantities.
\begin{figure}[tbp]\centering
\includegraphics[width=\linewidth]{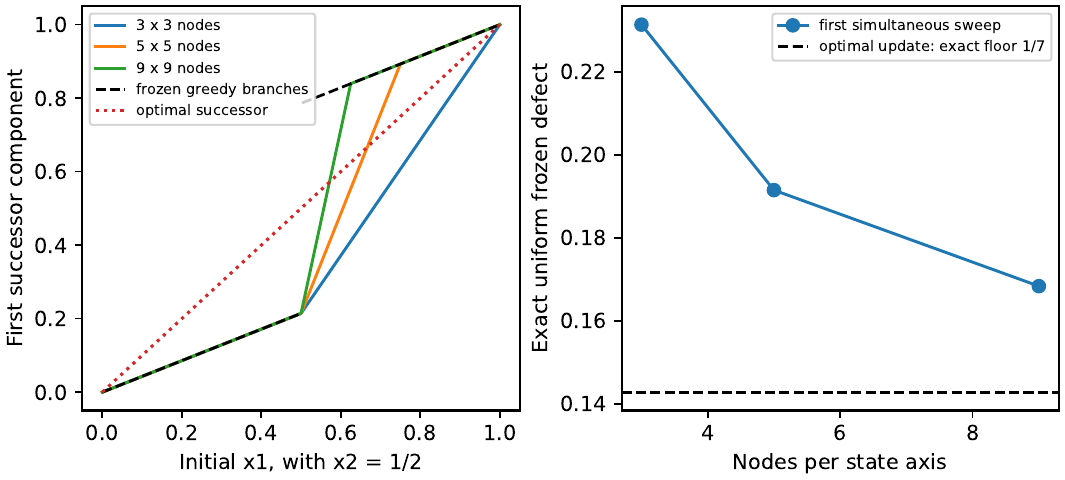}
\caption{Coupled example: first-sweep successor policies and exact original-tail defects. The positive floor survives continuous-actor mesh refinement.}\label{fig:coupled}
\end{figure}

\subsection{A certified robust improvement oracle}
For $x^+=ax+u+w$, use $a\in[.7,.8]$, $|w|\le1/200$, $X_s=[-1,1]$, $U=[-.35,.35]$, $T=2$, $\ell=x^2+.1u^2$ and $\phi=0$. The old last-stage actor is $.35(1-|x|)$. Its nonconvex value can attain the worst case at an interior disturbance, so checking only the original uncertainty vertices is insufficient.

The oracle splits the action interval at continuation kinks and minimizes the maximum of convex rational branch quadratics. Numerical search proposes a rational label; tangent-line minorants give a separate exact global lower certificate. All nodal gaps on 9, 17 and 33 nodes are below $2.3\cdot10^{-10}$. Exact all-state value losses after the second sweep are respectively $9/30250$, $1/4125$ and $3/19250$. Each satisfies \eqref{eq:robustrecursion}; the general Lipschitz recursion bound is deliberately conservative. Full interval certificates and the analytic optimal reference are supplied in Supporting Details, Section~\changed{\ref{S-sec:minimaxPI}}.

\subsection{Evaluation cost and state dimension}
The architectural benchmark uses
\[
A_d=.98I_d+.06\operatorname{tridiag}(1,0,1),\quad B=I_d,
\]
$X_s=[-1,1]^d$, $U=[-.35,.35]^d$, $\ell=\|x\|^2+.1\|u\|^2$ and $\phi=\|x\|^2$. The backup $u=-.2x$ proves invariance. Ten cases vary dimension $d=2,3,4$, horizon $T=4,8,12$ and mesh size. Vertex labels come from constrained optimal trajectory QPs. Their construction is a deployment comparator, not a timing of a nonconvex or minimax PI oracle.

OSQP 1.0.5 \cite{osqp} uses tolerances $10^{-9}$, cached factorization and warm starts. Benchmarks use single-thread Python on an AMD EPYC 9V74 virtual CPU under Linux; cached factorization, warm starts and full timing scopes are specified in the supplement. Table~\ref{tab:scaling} lists representative cases. The performance diagnostic is the sampled first-action gap $Q_0^*(x,\pi_0(x))-V_0^*(x)$, evaluated with an independent optimal-tail QP; it is not an all-state certificate or the value loss of a full interpolated policy.
\begin{table}[tbp]\centering\footnotesize
\caption{Representative horizon-eight cases: first-stage label construction, median query times and sampled maximum $Q^*$ gap on 256 common states.}\label{tab:scaling}

\ifdefined\ShowChanges\color{blue}\fi
\begin{tabular}{@{}rrrrrr@{}}\toprule
$d/n$ & Nodes & Build (s) & Actor ($\mu$s) & QP ($\mu$s) & Gap\\\midrule
2/5 & 25 & 0.003 & 23.5 & 92.4 & 0.0176\\
2/9 & 81 & 0.007 & 23.8 & 93.0 & 0.0100\\
2/17 & 289 & 0.026 & 23.7 & 93.2 & 0.0022\\
3/5 & 125 & 0.018 & 26.6 & 132.0 & 0.0319\\
3/7 & 343 & 0.048 & 27.1 & 139.9 & 0.0266\\
4/5 & 625 & 0.164 & 30.8 & 195.3 & 0.0413\\
\bottomrule\end{tabular}
\end{table}
Implicit Freudenthal evaluation accesses $d+1$ labels after sorting local coordinates. Label storage grows as $dn^d$; offline construction and approximation loss remain material costs. Faster online interpolation in these cases does not establish scalable global policy improvement.

\subsection{Unknown plant and bounded-disturbance deployment}
Use
\begin{equation}\label{eq:robustexperiment}
\begin{gathered}
A(\theta)=\begin{pmatrix}1.02&.08\\-.06&.96\end{pmatrix}+\theta I_2,
\quad B(b)=bI_2,\\
\theta\in[-.04,.04],\quad b\in[.96,1.04],\quad
X_s=[-1,1]^2,\quad U=[-.5,.5]^2.
\end{gathered}
\end{equation}
The common backup $K=-7I_2/20$ has exact contraction bound $201/250<\alpha=41/50$. Disturbances satisfy $\delta=0,.01,.03$. Sixteen bounded-residual transitions produce a six-vertex model posterior containing the unknown true parameter $(1/40,51/50)$; its area is $0.9253\%$ of the prior. Exact regressors and a valid residual bound are essential to this containment calculation.

At each vertex, a four-step nominal MPC proposal with stage cost $\|x\|^2+20\|u\|^2$ is rationalized and projected exactly onto \eqref{eq:contractC}. The $5$, $9$ and $17$ node-per-axis meshes respect the infinity-norm cones. Across prior and posterior policies, 7,900 rational coordinate/model inequalities and 1,344 cone checks certify full-domain contraction by Theorem~\ref{thm:ISS}.

Seven controllers share 24 initial-state/disturbance seeds over 60 steps at each disturbance level. The contraction-filter and mesh actors satisfy the observed constraints and ISS envelope on all 30,240 transitions; their all-state guarantee comes from the rational certificate. A separate outward-command boundary stress test distinguishes constraint preservation from contraction (Table~\ref{tab:stress}). The nominal projection can violate the state constraint under model mismatch, while robust state projection alone need not contract.
\begin{table}[tbp]\centering\small
\caption{Boundary stress at $\delta=.03$: maxima on a $41\times41$ state grid and all prior model vertices, with analytic disturbance maximization.}\label{tab:stress}
\begin{tabular}{@{}lrr@{}}\toprule
Filter & State violation & Contraction excess\\\midrule
Input clipping & 0.6900 & 0.8400\\
Nominal projection & 0.0537 & 0.6480\\
Robust projection & 0.0000 & 0.6420\\
Robust contraction & 0.0000 & 0.0000\\
\bottomrule\end{tabular}
\end{table}
\begin{figure}[tbp]\centering
\includegraphics[width=\linewidth]{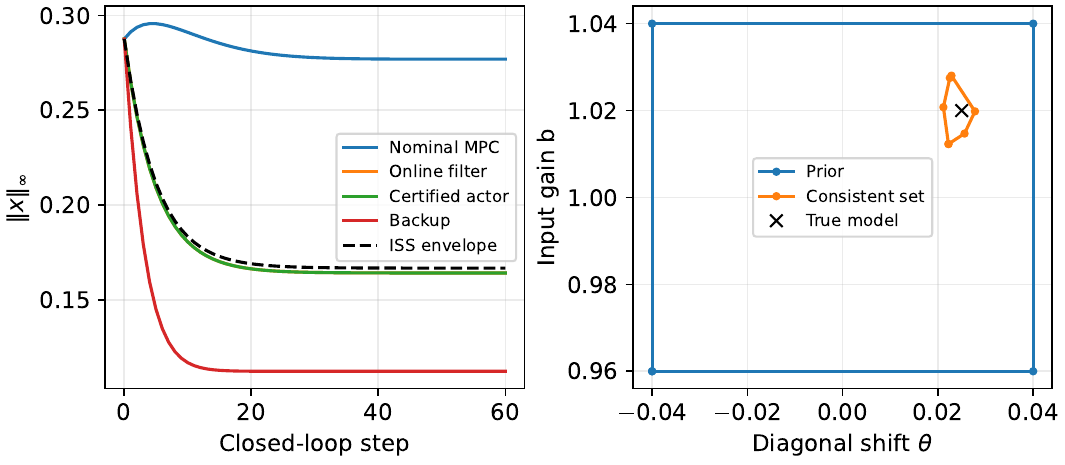}
\caption{Repeated deployment under an aligned bounded disturbance, with the ISS envelope, and the data-consistent uncertainty set.}\label{fig:robust}
\end{figure}
With $\delta=.03$ and input-feasible absolute actuation error $\rho=.01$, an additional 5,120 adversarial model-switching steps satisfy the error-aware envelope with effective disturbance $.0404$ and ultimate radius $.0404/.18$. These experiments certify deployment separately from the minimax improvement oracle: the projected MPC labels do not establish unrestricted robust optimality or a vanishing restriction price.

\section{Discussion}
The main limitation concerns a continuous actor's frozen improvement target, not merely a gradient suppressed by saturation. Explicit separation inequalities quantify the floor, and objective/fiber bounds identify when it persists. Weighted error can shrink through steeper transitions while the uniform floor stays positive.

The constructive value recursion retains both continuations and requires validated global labels. Its minimax extension uses a rectangular adversary, while stable repeated deployment requires a separate contraction certificate. Persistent bounded disturbances yield an ultimate neighborhood; zero disturbance yields exponential convergence. A nonvanishing stabilizing restriction price limits the robust value accuracy. Mesh growth, global oracles and conservative horizon factors remain computational limitations. The results do not imply convergence of arbitrary neural training or safety outside the declared uncertainty sets. The convergence statements concern policy values and
self-defects; convergence of parameters and eventual
active-set identification require additional analysis.

\section*{Disclosure on AI Use}
The authors developed the mathematical results and proofs and implemented the core computational methods. ChatGPT (OpenAI) and Claude (Anthropic) were used for language editing, LaTeX formatting, assistance with selected coding tasks, and supplementary checks of calculations and references. The authors take responsibility for the final manuscript and accompanying materials.
\clearpage
\section*{Supporting Details}
\setcounter{section}{0}
\renewcommand{\thesection}{SM\arabic{section}}
\renewcommand{\thesubsection}{\thesection.\arabic{subsection}}
\renewcommand{\thesubsubsection}{\thesubsection.\arabic{subsubsection}}
\renewcommand{\theHsection}{SM\arabic{section}}
\renewcommand{\theHsubsection}{\theHsection.\arabic{subsection}}
\renewcommand{\theHsubsubsection}{\theHsubsection.\arabic{subsubsection}}
\section{Scalar weighted closure}\label{S-sec:weighted}
Weighted improvement conditions in policy optimization \cite{bhandari,chen2026} cannot be replaced silently by a supremum norm. The same example quantifies the distinction. Fix $\beta=1$, so $X_s=[-1/4,5/4]$, and let $\nu$ be the uniform probability measure on $X_s$. For $L\ge1$ define
\[
R_L=\inf_{\substack{\sigma:X_s\to[0,1]\\\operatorname{Lip}(\sigma)\le L}}
\int_{X_s}[q_1(x,\sigma(x))-m_1(x)]\,\nu(dx).
\]
\begin{theorem}[Weighted error versus actor regularity]\label{S-thm:weighted}
For every $L\ge1$,
\begin{equation}\label{S-eq:weighted}
\frac{1}{384(L+1)}\le R_L\le\frac{1}{72L-36}.
\end{equation}
Thus $R_L=\Theta(L^{-1})$, while the uniform closure floor remains $1/8$ independently of $L$. Over all continuous feasible actors the weighted infimum is zero and is not attained.
\end{theorem}
\noindent The proof is given in Section~\ref{S-proof:thm:weighted}.

The order is sharp, while its constants need not be optimal. A small mean actor loss does not establish a uniform guarantee, and the uniform obstruction does not refute a conditional weighted-closure theorem.

\section{Sharpness of the continuation-error coefficient}
\begin{proposition}[Universal upper coefficient and its sharpness]\label{S-prop:sharp}
If an optimal first-action selector $\pi_t^*$ is continuous and feasible, and
$0\le V_{t+1}^\pi-V_{t+1}^*\le\delta_{\mathrm{tail}}$ uniformly, then
\begin{equation}\label{S-eq:universal}
\inf_{\sigma\text{ continuous, feasible}}\sup_x b_t(\sigma\mid\pi;x)\le\delta_{\mathrm{tail}}.
\end{equation}
The coefficient one is sharp over the class of problems considered here, including instances with affine nominal actors and projection-induced switching.
\end{proposition}
\noindent The proof is given in Section~\ref{S-proof:prop:sharp}.

\section{Supporting proofs}\label{S-sup:proofs}
This section proves the auxiliary results stated above and records the exact margins used in the coupled example. Proofs of the main-article results are given there. All model assumptions and principal conclusions are also stated in the main article; cross-references prefixed by a main-article number identify those statements.

\subsection{Proof of Proposition~\ref{S-prop:sharp}}\label{S-proof:prop:sharp}
\begin{proof}
Take $\sigma=\pi_t^*$. Its frozen value is at most $V_t^*+\delta_{\mathrm{tail}}$, whereas $m_t^\pi\ge V_t^*$. For sharpness, Theorem~\ref{thm:barrier} has ratio $c_\beta/\delta_{\mathrm{tail}}=1/(1+\beta)\to1$ as $\beta\downarrow0$. Every member has a positive-definite trajectory Hessian, but no common positive lower bound on that Hessian is imposed across the family; $X_s$ also varies with $\beta$. This is a sharp coefficient over the stated problem class, not over a class with fixed curvature and fixed state-set diameter.
\end{proof}

\subsection{Proof of Theorem~\ref{S-thm:weighted}}\label{S-proof:thm:weighted}
\begin{proof}
First restrict an arbitrary actor to $[0,1]$. The proof of Theorem~\ref{thm:barrier} can use the endpoints $0,1$ in this case: a wrong-half action there has defect at least $1/2$, so the restricted supremum is at least $c=1/8$. Let $f(x)=q_1(x,\sigma(x))-m_1(x)$. On $[0,1]$, the branch slopes give
\[
|f(x)-f(y)|\le(2+2L)|x-y|.
\]
Indeed, the action slopes of $q_1$ have magnitude at most two, and the state slopes of $q_1-m_1$ at fixed action have magnitude at most two, including one-sided slopes at their switches. Hence $f$ is $K$-Lipschitz with $K=2+2L$.

At a point where $f\ge c$, nonnegativity implies $f(x)\ge(c-K|x-x_c|)_+$. The smallest integral of this cone on an interval of length one occurs when its peak is at an endpoint; since $c/K<1$, it is $c^2/(2K)$. The density of $\nu$ is $2/3$. Consequently
\[
\int_{X_s}f\,d\nu\ge\frac23\frac{c^2}{2K}=\frac{1}{384(L+1)}.
\]

For the upper bound, set $d=1/(4L-2)$ and use the continuous actor
\begin{equation}\label{S-eq:weightedactor}
\sigma_L(x)=\begin{cases}
0,&x\le0,\\
x/2,&0\le x\le1/2-d,\\
1/2+L(x-1/2),&|x-1/2|\le d,\\
(1+x)/2,&1/2+d\le x\le1,\\
1,&x\ge1.
\end{cases}
\end{equation}
Adjacent formulas agree, and all slopes have magnitude at most $L$. Its defect vanishes off the central interval and on either half of that interval is
$\tfrac18(1-|x-1/2|/d)^2$. Integration against $\nu$ gives $d/18=1/(72L-36)$. This tends to zero, while the uniform maximum remains $1/8$.

Finally, zero weighted defect for a continuous actor would imply zero defect at every state: the integrand is continuous, nonnegative, and $\nu$ has full support. That contradicts Theorem~\ref{thm:barrier}. Therefore the zero infimum is not attained.
\end{proof}

\subsection{Exact feasibility margins in the coupled example}\label{S-sup:branchmargins}
The affine successor branches in Theorem~\ref{thm:coupled} are
$y^-=(3x_1/7,x_2+2x_1/7)$ and
$y^+=((3x_1+4)/7,x_2+2(x_1-1)/7)$. Table~\ref{S-tab:branchmargins} gives exact component ranges of $u^\pm=y^\pm-A_0x$. They follow by evaluating affine functions at interval or box vertices.
\begin{table}[tbp]\centering\small
\caption{Exact nominal input ranges for the two successor branches. The path is $x=(s,1/2)$, $0\le s\le1$; the band is $D_0=[1/4,3/4]^2$.}\label{S-tab:branchmargins}

\renewcommand{\arraystretch}{1.5}
\begin{tabular}{@{}llcc@{}}\toprule
Domain & Branch & Range of $u_1$ & Range of $u_2$\\\midrule
Path & $y^-$ & $[-\frac{11}{56},-\frac{1}{8}]$ & $[\frac{1}{4},\frac{2}{7}]$\\
Path & $y^+$ & $[\frac{3}{8},\frac{25}{56}]$ & $[-\frac{1}{28},0]$\\
Band & $y^-$ & $[-\frac{27}{112},-\frac{9}{112}]$ & $[\frac{15}{112},\frac{45}{112}]$\\
Band & $y^+$ & $[\frac{37}{112},\frac{55}{112}]$ & $[-\frac{17}{112},\frac{13}{112}]$\\
\bottomrule\end{tabular}

\end{table}
For $\|A-A_0\|_\infty\le1/40$ and $x\in[0,1]^2$, each input component changes by at most $1/40$. Subtracting or adding this amount to every table endpoint leaves all inputs in $[-3/5,4/5]$. Both successor branches lie in $[0,1]^2$ on the path and band, so feasibility holds throughout those sets and the whole declared model neighborhood. At $x=(1/2,1/2)$, exact evaluation gives $q_A(x,y^-)=q_A(x,y^+)=3/28$ and $q_A(x,x)=1/4$, hence the gap $1/7$. \changed{A separate rational-arithmetic checker reconstructs these bounds and verifies stored minimax, contraction and identification certificates without importing the generating modules or invoking a numerical optimizer; see Section~\ref{S-sup:verification}.}

\section{Exact minimax action-cost example}\label{S-sup:minimaxexample}
An exact action-level illustration uses $x\in[0,1]$, $u\in\C_{\delta_u}:=[\delta_u,1-\delta_u]$ and
\begin{equation}\label{S-eq:minimaxexample}
q_\eta(x,u)=\frac34(u-x)^2+\min\{u^2,(1-u)^2\}
+\max_{|\xi|\le\eta}\xi(2u-1).
\end{equation}
For $0\le\eta\le1/20$, $0\le\delta_u\le1/10$, its continuous-policy floor is exactly
$\mathfrak c(q_\eta,\C_{\delta_u})=(1-2\eta)^2/7$.
To verify this, the two constrained branch minimizers are the clipped versions of
$(3x/4+\eta)/(7/4)$ and $(3x/4+1-\eta)/(7/4)$, switching at $x=1/2$.
The crossing action $u=1/2$ has its smallest defect there, equal to the displayed floor. Wrong-half endpoint defects exceed it, giving the lower bound by Proposition~\ref{prop:path}. For the upper bound use $u=\clip(x,\delta_u,1-\delta_u)$. On $[\delta_u,1/2]$ its defect is bounded by $(x-\eta)^2/(7/4)$; on $[0,\delta_u]$ it is bounded by the maximum of
$(7/4)\delta_u^2$ and $(\delta_u-\eta)^2/(7/4)$. These are below the central floor in the stated parameter range; symmetry treats the other half. The generic bound \eqref{eq:nestedfloor} uses $L_u=2$, $\eta_Q=\eta$ and $\eta_C=\delta_u$. This illustrates minimax objective perturbation, not a complete disturbed-plant benchmark.

\section{Refining a valid uncertainty set}\label{S-sup:membership}
\subsection{Set-membership learning of the uncertainty set}
The deployment certificate can use an uncertainty set refined by data, provided true-model containment is maintained.

Suppose $A(\theta),B(\theta)$ depend affinely on an unknown parameter in a known initial polytope $\Theta_0$. For observed transitions $x_{s+1}$ with bounded process/measurement residual $e_s\in\mathcal E$, form
\begin{equation}\label{S-eq:membership}
\Theta_N=\Theta_0\cap\bigcap_{s<N}\{\theta:
x_{s+1}-A(\theta)x_s-B(\theta)u_s\in\mathcal E\}.
\end{equation}
With exact regressors and a valid residual bound this is a polytope containing the true parameter, by direct substitution. Its affine image supplies the model vertices above. Nested sets can reduce conservatism; actors must be certified against the set used for deployment. A common backup and common $\alpha$ preserve the preceding bound under such updates. Incorrect noise bounds, noisy regressors without suitable enlargement, and unmodelled dynamics invalidate the containment argument. No parameter-consistency rate or unrestricted model-learning theorem is inferred from finite data.

\section{Auxiliary performance and policy-distance results}\label{S-sup:performance}

We return to the nominal benchmark to connect the transfer estimates with actual cost changes, runtime errors and stationarity.

\subsection{Exact improvement identity and separated errors}
A telescoping identity converts frozen action-value differences into a statement about the trajectory of the updated policy.

For feasible old policy $\pi$ and new policy $\sigma$, define $x_{j+1}^\sigma=Ax_j^\sigma+B\sigma_j(x_j^\sigma)$. Subtracting and telescoping the old value gives the standard finite-horizon identity
\begin{equation}\label{S-eq:performance}
V_t^\sigma(x)-V_t^\pi(x)
=\sum_{j=t}^{T-1}\left[Q_j^\pi(x_j^\sigma,\sigma_j(x_j^\sigma))-V_j^\pi(x_j^\sigma)\right].
\end{equation}
The trajectory here is the new trajectory. Since the bracket equals $b_j(\sigma\mid\pi;x_j^\sigma)-g_j^\pi(x_j^\sigma)$, Theorem~\ref{thm:transfer} yields
\begin{equation}\label{S-eq:costbound}
\begin{aligned}
V_t^{\pi^{k+1}}(x)-V_t^{\pi^k}(x)
&\le-\sum_{j=t}^{T-1}g_j^{\pi^k}(x_j^{k+1})\\
&\quad+\sum_{j=t}^{T-1}\left[L_j^*h_k+\varepsilon_{k,j}+2d_{k,j+1}\right].
\end{aligned}
\end{equation}
Here $\varepsilon_{k,j}=2c_{k,j}+s_{k,j}+\omega_{k,j}(a_{k,j}+\sqrt{2f_{k,j}})$ is the complete nodal error from Lemma~\ref{lem:nodal}.
This displays separately critic error, action-solver error, actor transfer error and filter-solver error, as well as spatial discretization and the old-tail term. If their total is smaller than the old self-defect sum on this trajectory, strict improvement follows. Uniform monotonic improvement at every sweep is not asserted. In particular, an interpolated greedy actor can have a larger local cost than the old actor even when it ultimately converges in value.

A fully computable conservative bound may replace $d_{k,t}$ by $D_{k,t}$. Start with any finite cost-range bound on feasible policies, for example the sum of stage/terminal cost oscillations on $\mathcal H$ and $X_s$, and set
\[
D_{k+1,T}=0,\qquad
D_{k+1,t}=e_{k,t}+D_{k,t+1}+D_{k+1,t+1}.
\]
Induction gives $d_{k,t}\le D_{k,t}$. Exact optimal values are needed for experimental benchmarking, not for the validity of this recursion.

\subsection{Feasible errors during runtime filtering}
The nodal $f_{k,t}$ in Lemma~\ref{lem:nodal} concerns label construction. In the basic algorithm, the deployed nominal interpolant is already feasible and its exact projection is itself. A distinct runtime solver error must not be silently identified with a training-node error. It admits the following extension.

\begin{corollary}\label{S-cor:runtime}
Let $\bar\pi_t^{k+1}$ be the interpolant in \eqref{eq:actor}. Suppose the actually executed action $\widetilde\pi_t^{k+1}(x)$ is feasible for every $x$ and
$\sup_x\norm{\widetilde\pi_t^{k+1}(x)-\bar\pi_t^{k+1}(x)}\le\rho_{k,t}$.
Define
\[
K_t=\sup_{(x,u)\in\mathcal H}\lVert\nabla_u\ell_t(x,u)\rVert+\lVert B\rVert L_{t+1}^*.
\]
Then \eqref{eq:recursion} holds for the executed policy after replacing $e_{k,t}$ by $e_{k,t}+K_t\rho_{k,t}$. A feasible approximate runtime projection of the interpolant with objective error $f^{\rm run}_{k,t}$ permits $\rho_{k,t}=\sqrt{2f^{\rm run}_{k,t}}$. Hence vanishing such terms preserve value convergence whenever the nodal guarantees continue to hold for the actually frozen executed policies.
\end{corollary}
\begin{proof}
On every fixed feasible action fiber, $Q_t^*$ is $K_t$-Lipschitz by the stage-cost gradient bound and Lemma~\ref{lem:convex}. Its action-value error at the executed action exceeds that at the interpolant by at most $K_t\rho_{k,t}$. Add the actually executed new tail error exactly as in Theorem~\ref{thm:transfer}. For the runtime projection, the feasible command's optimal objective is zero, so the objective error gives the stated distance bound.
\end{proof}

The finite branch-enumeration implementation remains constructive when executed policies remain finite PWA, or when another certified global action oracle is available. Arbitrary discontinuous runtime solver behavior need not preserve that computability premise. Feasibility is indispensable: this corollary supplies no exact safety guarantee from an infeasible solver residual. The experiments use $\rho=0$.

\subsection{What kind of stationarity follows}
We finally identify the global self-defect and constrained first-order consequences of uniform value convergence.

\begin{proposition}\label{S-prop:posterior}
For every feasible continuous policy,
\begin{equation}\label{S-eq:posterior}
0\le g_t^\pi(x)\le V_t^\pi(x)-V_t^*(x),\qquad
\sup_x(V_t^\pi-V_t^*)\le\sum_{j=t}^{T-1}\sup_x g_j^\pi(x).
\end{equation}
Thus uniform value convergence implies uniform vanishing of global self-defects, which remain defined at every switching state.
\end{proposition}
\begin{proof}
Because $V_{t+1}^\pi\ge V_{t+1}^*$, the Bellman minima satisfy $m_t^\pi\ge V_t^*$, proving the first inequality. For the second, test an optimal first action in $m_t^\pi$ to get
$V_t^\pi(x)-V_t^*(x)\le g_t^\pi(x)+\sup(V_{t+1}^\pi-V_{t+1}^*)$. Iterate backward from the zero terminal error.
\end{proof}

If a family of differentiable frozen action values has a \emph{common} $L$-Lipschitz action gradient and $0<\alpha\le1/L$, the descent lemma and projection optimality give
\begin{equation}\label{S-eq:Gbound}
g_t^{\pi^k}(x)\ge\frac\alpha2\norm{G_\alpha^{\pi^k}(t,x,\pi_t^k(x))}^2.
\end{equation}
Indeed, testing the projected step in the global minimum gives this inequality after the usual sufficient-decrease bound. It implies vanishing $G$ under these additional assumptions. They are not automatic in the present filtered problem. In the nonsmooth case, a selected branch derivative is not used to claim \eqref{S-eq:Gbound}.

\begin{corollary}[Uniform convergence of executed policies under curvature]\label{S-cor:policy}
Suppose, in addition, that $u\mapsto\ell_t(x,u)$ is $\mu_t$-strongly convex on each feasible fiber, with $\mu_t>0$ independent of $x$. Then the optimal first action $\pi_t^*(x)$ is unique and every feasible policy satisfies
\begin{equation}\label{S-eq:policy}
\sup_{x\in X_s}\|\pi_t(x)-\pi_t^*(x)\|
\le\sqrt{\frac{2\sup_x(V_t^\pi(x)-V_t^*(x))}{\mu_t}}.
\end{equation}
Consequently Theorem~\ref{thm:transfer} gives uniform convergence of executed policies. The finite-accuracy construction gives the bound
$\sup_x\|\pi_t^K-\pi_t^*\|\le\sqrt{2(2^{T-t}-1)e/\mu_t}$ after $K\ge T$ sweeps.
\end{corollary}
\begin{proof}
Convexity of $V_{t+1}^*$ makes $Q_t^*(x,\cdot)$ $\mu_t$-strongly convex. For its minimizer $u^*$ and a feasible $u$, apply strong convexity on the segment $(1-s)u^*+su$ and use optimality at $u^*$. Division by $s>0$ and $s\downarrow0$ give
$Q_t^*(x,u)-V_t^*(x)\ge(\mu_t/2)\|u-u^*\|^2$ without differentiability. Since $V_t^\pi(x)\ge Q_t^*(x,\pi_t(x))$, the stated bound follows. This is the usual strong-convexity quadratic-growth implication, not a separate optimization principle.
\end{proof}

Without curvature, uniform policy convergence is not asserted. If a policy subsequence does converge uniformly and its value losses vanish, continuity of the finite-horizon recursion identifies its limit as optimal. Parameters, active sets and asymptotic closed-loop stability remain different objects. Neither uniform policy convergence nor finite-horizon feasibility alone establishes infinite-horizon or receding-horizon stability.

\section{Full computational protocols}\label{S-sup:experiments}
\begin{figure}[tbp]\centering
\includegraphics[width=\linewidth]{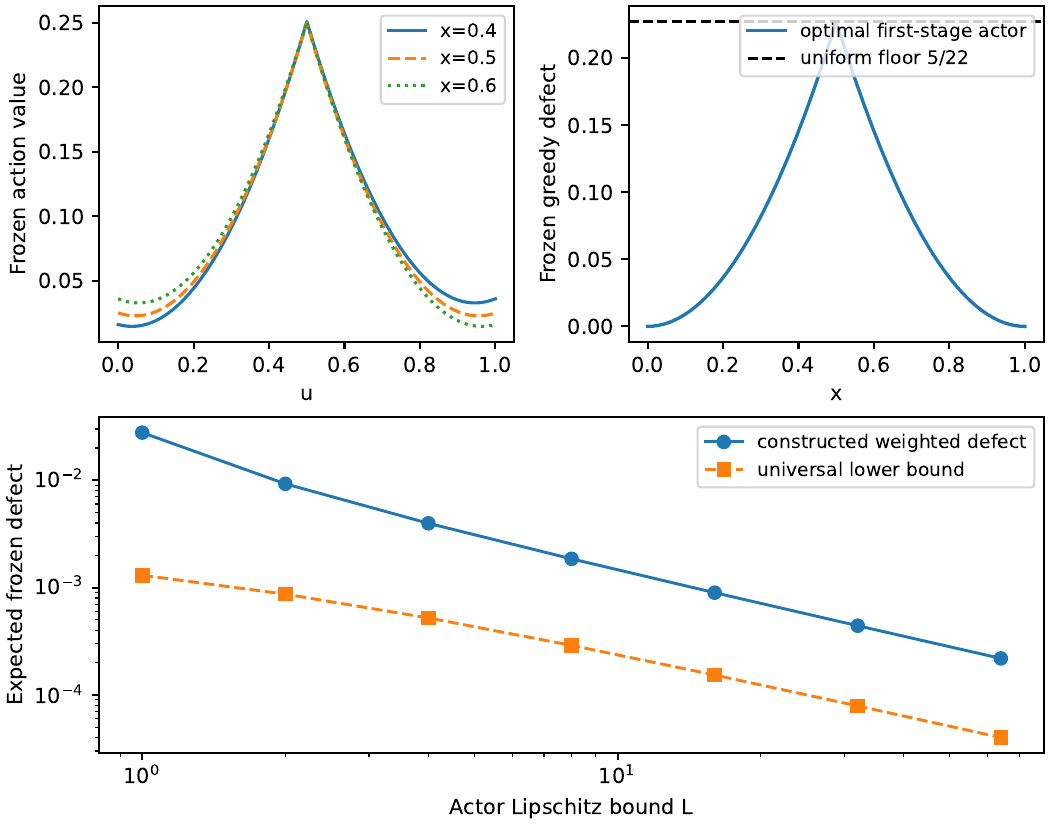}
\caption{Projection-only example and norm dependence. The top panels use $\beta=1/10$: an affine nominal continuation creates a two-branch frozen objective, and the optimal first-stage policy attains the uniform floor $5/22$. The bottom panel uses $\beta=1$: exact weighted defects of \eqref{S-eq:weightedactor} and the lower bound \eqref{S-eq:weighted}; every plotted actor still has uniform defect $1/8$.}\label{S-fig:barrier}
\end{figure}
\subsection{Scope and reproducibility}\label{S-sec:experiments}
The experiments test the mathematical mechanisms on problems small enough to admit independent exact references. They are not a robotics/energy benchmark or evidence of practical superiority. The reference construction, numerical metrics and experimental environment are described below. 

\changed{A separate rational-arithmetic certificate checker was used. It checks the coupled feasibility margins and obstruction identities, all recorded minimax nodal tolerances and all-state value gaps, and every stored robust label and mesh cone. It also reconstructs the uncertainty-set halfspaces from the recorded transitions. Section~\ref{S-sup:verification} states the checks and their scope.}

\subsection{One-dimensional saturation and existing corrections}
On $q(u)=(u-1/2)^2$, $0\le u\le1$, start from nominal command $\theta_0=2$. We compare filtered parameter gradient; a per-step squared-distance-to-feasible-action penalty; projected action gradient followed by exact actor transfer; a feasible Frank--Wolfe step with exact line search; and direct scalar QP minimization. The first two are simple illustrative instances of existing projection/penalty ideas, not implementations of a full learned penalty critic from \cite{markgraf}. The Frank--Wolfe comparison instantiates the feasible action-update idea of \cite{lin}, not its neural training pipeline. With step $1/4$, the distance penalty halves the excess $\theta-1$ at each step but the nominal iterate remains strictly above one at every finite iteration. Consequently the executed action remains $u=1$ and the cost remains $1/4$.

After 80 steps, filtered gradient and this distance penalty both have cost $1/4$ and $|G_1|=1$. Projected action gradient has cost $2^{-162}$ and $|G_1|=2^{-80}$. Frank--Wolfe with exact line search and direct QP reach $u=1/2$, cost zero and residual zero in one step. All actions are feasible. These are exact rational calculations. They show why action correction helps in this smooth scalar example; they do not establish novelty or a failure of all penalty strategies.

\subsection{Projection-only obstruction and the weighted norm}
For $\beta\in\{1,1/2,1/4,1/10,1/25,1/100\}$, the new script checks \eqref{eq:mexplicit} by independent global minimization of the two constrained rational quadratics at 401 rational states over $X_s$. At each state it also verifies the attaining actor bound and the crossing-action lower inequality. This yields 2,406 checks of each of these three statements, 24 endpoint checks and three symbolic polynomial identities. These point checks support reproducibility; the uniform lower bound follows from the analytic intermediate-value proof.

For $\beta=1/10$, the exact floor is $5/22$, the tail error is $1/4$, and both optimal nominal actors are identities. Thus the simultaneous update is optimal although it cannot pass a uniform frozen test below $5/22$. For the weighted result with $\beta=1$, seven actor slopes $L=1,2,4,8,16,32,64$ are checked by exact symbolic integration. Their weighted defects equal $1/(72L-36)$, their uniform defects remain $1/8$, and the lower bound \eqref{S-eq:weighted} holds. The bottom panel of Figure~\ref{S-fig:barrier} displays the two proved orders.

\subsection{Constrained linear control with an all-state QP reference}
The next experiment tests actor transfer against an independently constructed all-state trajectory-QP reference.

We use
\begin{equation}\label{S-eq:experiment}
\begin{gathered}
A=4/5,\quad B=1,\quad X_s=X=[-1,1],\quad U=[-1/4,1/4],\\
T=4,\qquad\ell(x,u)=x^2+u^2/10,\qquad\phi(x)=x^2.
\end{gathered}
\end{equation}
Invariance holds: $u=-x/4$ is feasible and sends $x$ to $11x/20\in[-1,1]$. Here no inner-set conservatism is introduced. The action fiber is $[\max\{-1/4,-1-4x/5\},\min\{1/4,1-4x/5\}]$, which varies near the state boundary. It equals $U$ on $|x|\le15/16$, so this example alone gives limited evidence about active state constraints. The initial actor interpolates the upper feasible bound at all grid nodes; it is feasible throughout the interval. The deployed nominal command is the feasible interpolant itself, initially and after updating. Its actual exact-filter intervention is therefore zero. A separate diagnostic compares the initial actor with the reference command $v_{\rm ref}=1$ and with $F(x,1)$; this reference-command correction is not identified with actual runtime filter intervention.

Three equally spaced grids have $N=9,17,33$ nodes, hence $h=2/(N-1)$. We compare four simultaneous mesh-PI sweeps; one backward pass; and interpolation of the exact first-action QP policy at the same nodes. The latter is the natural approximate-explicit-control comparator. Every nodal improvement solve enumerates the affine rollout branches and minimizes their rational quadratics globally. No critic or actor-fitting error is introduced in these runs. Their purpose is to isolate interpolation and update ordering, not to simulate noisy learning. Lemma~\ref{lem:nodal} covers additional errors analytically.

The reference is built independently by input-box Karush--Kuhn--Tucker (KKT) enumeration of the condensed trajectory QP, for all initial states. For each remaining horizon, every valid input-bound signature supplies an affine optimizer and a quadratic optimal value on a rational validity interval. The union is checked to cover $[-1,1]$, and every optimizer is checked against \emph{all} state constraints. A feasible box-QP minimizer is also optimal for the state-constrained QP, since it minimizes over a superset. This avoids silently omitting state constraints. There are respectively $3,5,5,5$ nonempty regions for horizons one through four.

At $x_0=9/10$ the exact optimum is
\begin{equation}\label{S-eq:reference}
J^*=\frac{430708011}{406250000}=1.0602043347692307\ldots,
\qquad
u^*=\left(-\frac14,-\frac14,-\frac{5238}{56875},-\frac{72}{11375}\right).
\end{equation}
The reference is certified over the entire interval by the enumerated validity regions. A numerical SLSQP solution of the same convex QP provides a conventional constrained-optimization baseline. The actual run's absolute objective error is below $2\cdot10^{-15}$ and its maximum recorded constraint violation is zero at floating precision. The rational KKT certificate, not SLSQP's success flag, establishes exact optimality.

\begin{table}[tbp]\centering\small
\caption{Results at the final indicated update. Uniform value loss is maximized exactly over the entire state interval by rational piecewise-quadratic comparison, not estimated on a grid. All reported methods are feasible; updated interpolants require zero runtime filter intervention.}\label{S-tab:results}
\begin{tabular}{@{}lrrrrr@{}}\toprule
Method & Nodes & Sweeps/passes & Nodal queries & $V_0(0.9)$ & $\sup_x(V_0-V_0^*)$\\\midrule
Simultaneous PI & 9 & 4 & 144 & 1.06202923 & $0.0034842$ \\
Backward PI & 9 & 1 & 36 & 1.06202923 & $0.0034842$ \\
Exact-QP labels & 9 & 1 & 36 & 1.06202923 & $0.0034842$ \\
Simultaneous PI & 17 & 4 & 272 & 1.06020433 & $0.0003921$ \\
Backward PI & 17 & 1 & 68 & 1.06020433 & $0.0003921$ \\
Exact-QP labels & 17 & 1 & 68 & 1.06020433 & $0.0003921$ \\
Simultaneous PI & 33 & 4 & 528 & 1.06020433 & $0.0002081$ \\
Backward PI & 33 & 1 & 132 & 1.06020433 & $0.0002081$ \\
Exact-QP labels & 33 & 1 & 132 & 1.06020433 & $0.0002081$ \\
\bottomrule\end{tabular}
\end{table}

The three constructions yield the same final actor on each of these grids. That agreement is a useful sanity check and supplies no evidence of superiority over QP-label interpolation. Matching the reference at $x_0=0.9$ on the finer grids does not mean global policy optimality: Table~\ref{S-tab:results} records strictly positive uniform loss.

\begin{figure}[tbp]\centering
\includegraphics[width=.98\linewidth]{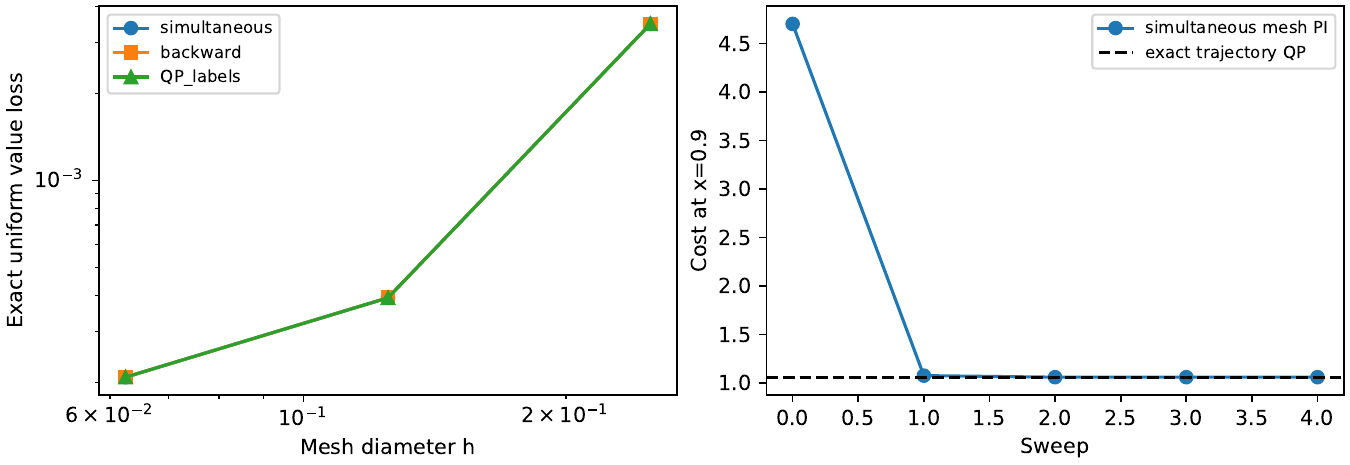}
\caption{Left: exact uniform value loss at the final update. The three methods coincide on this example; overlaid markers denote equal data. Right: cost versus simultaneous sweep at $x_0=0.9$ on 17 nodes. The dashed reference is the exact trajectory QP.}\label{S-fig:control}
\end{figure}

\subsection{Coupled state constraints and update ordering}
For \eqref{eq:coupledmodel} use $A=A_0$. At each stage the initial domain is $[0,1]^2$. The old last-stage policy is \eqref{eq:coupledtail}, and the initial first policy is the exact safety projection of the constant command $(1,1)^\top$. This initial filter binds actuator limits in some regions and next-state limits in others. All updated nominal policies are feasible triangular interpolants.

At a fixed state, the two branches $y_1\le1/2$ and $y_1\ge1/2$ of \eqref{eq:coupledq} are strictly convex QPs on rectangles. We enumerate their rational KKT regions independently of the mesh. There are 14 nonempty region descriptions. Exact polygon areas and pairwise intersections verify coverage of the unit square for each branch. Independent rectangle-edge minimization checks 861 rational states. For an actor triangle and an old-branch region, $q_A(x,y_{\rm actor}(x))-m_{A,\rm branch}(x)$ is quadratic. Intersecting their polygons and maximizing at vertices, edge critical points and any interior stationary point yields the exact global frozen defect. Taking all valid branch regions computes the maximum against the minimum of both branches, without sampling the state domain.

We use $n\times n$ vertex grids with $n=3,5,9$ and split each grid square into two triangles. The first simultaneous sweep makes the last-stage actor exactly optimal, but its first-stage labels still use the old tail. Hence its actual value is the convex quadratic stage cost on each actor triangle; maximizing at vertices gives the exact uniform value loss $3/49$. A second sweep yields the optimal affine actor exactly. One backward pass and direct optimal-QP labels do so immediately. In the latter case the independent reference is the feasible zero-cost policy $(I-A)x$; nonnegativity of both quadratic costs certifies its optimality. Twenty floating trajectory-QP solves from a fixed seed provide an additional numerical check, not the exact certificate.

\begin{table}[tbp]\centering\small
\caption{Coupled example: exact first-sweep losses. The frozen defect uses the \emph{original} continuation, including when evaluating an optimal updated policy. Every interpolant is feasible on the whole square.}\label{S-tab:coupled}
\begin{tabular}{@{}rrrr@{}}\toprule
Grid & Triangles & Uniform actual value loss & Uniform original-tail defect\\\midrule
$3\times3$ & 8 & $3/49$ & $28/121$\\
$5\times5$ & 32 & $3/49$ & $484/2527$\\
$9\times9$ & 128 & $3/49$ & $1444/8575$\\\bottomrule
\end{tabular}
\end{table}
For the optimal actors from the second simultaneous sweep, backward pass or QP labels, the uniform actual loss and current-policy self-defect are zero, whereas the original-tail defect is exactly $1/7$. This explicitly distinguishes policy quality, old frozen certification and update ordering. The designed example illustrates the theorem; it is not a stabilization or speed benchmark.

\begin{figure}[tbp]\centering
\includegraphics[width=.98\linewidth]{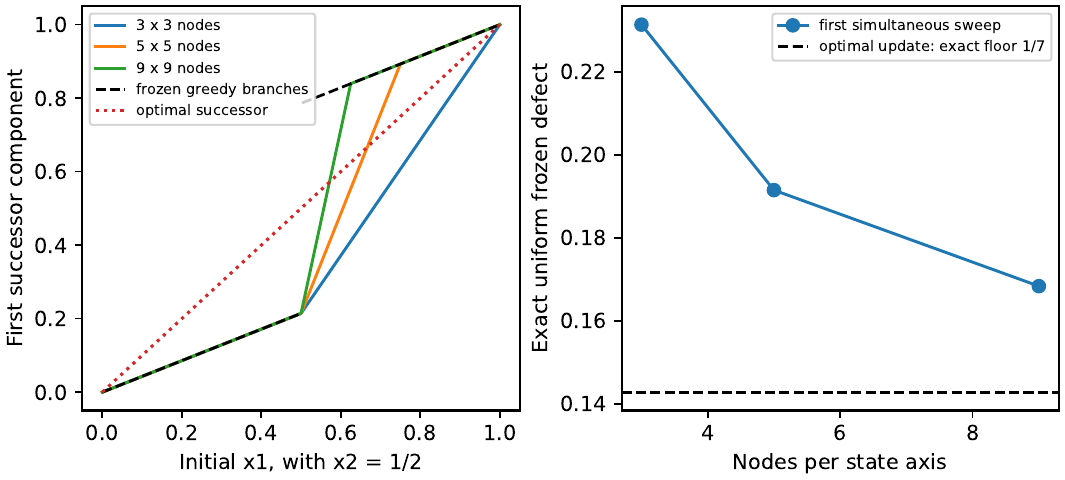}
\caption{Coupled moving-constraint example. Left: first-sweep successor policies along $x_2=1/2$, the discontinuous old greedy branches, and the optimal successor. Right: exact uniform old-tail defects. Refining a continuous actor does not remove the positive frozen floor.}\label{S-fig:coupled}
\end{figure}

As a projection diagnostic, the raw affine continuation has maximum next-state violation one on the unit square. Projection onto $U$ alone reduces this maximum to $11/20$; the state-dependent safety projection makes it zero. These maxima follow directly from the affine/clipped formulas and are also checked on a $21\times21$ grid. The input-only comparator does not satisfy the theorem's feasibility premise. Six exact integrations for Corollary~\ref{cor:coupledweighted}, with $p=1,2,4,8,16,32$, confirm weighted defect $1/(21p)$ and unchanged uniform defect $1/7$ on $D_0$.

The closed-loop diagnostics include actual interventions and binding signatures. Starting from $(0,0)$, the initial filter executes successor $(4/5,4/5)$ with both actuator upper bounds active, followed by successor $(1,4/5)$ with the first next-state upper bound active. Thus an actual trajectory changes binding sets. At the central initial state, the first simultaneous sweep has cost and current self-defect $3/49$ and smooth projected-gradient residual $3/7$ with $\alpha=1/4$; an optimal updated actor has all three equal to zero. The CSV keeps these current-policy metrics separate from the original-tail defect.

The code reports nodal-query and convex-branch-problem equivalents separately from execution time: its exact oracle evaluates precomputed KKT regions and analytic labels, rather than solving a fresh floating QP at every query. First-sweep actor construction and exact verification are timed separately. Tracked peak Python allocation is reported for construction only; it excludes native allocations, reference preparation, verification and interpreter baseline. These scoped diagnostics do not establish scalability with state dimension or horizon.

\subsection{Metrics, switching, and computational cost}
The numerical outputs distinguish actual performance, frozen-target defects and implementation diagnostics. The CSV files report cost, constraint violation, global rollout self-defect, the smooth residual \eqref{eq:G}, actual filter intervention and separate reference-command/projection differences. At a kink, the smooth residual is marked undefined; the global self-defect remains valid. For example, at $x=.9$ the initial 9-node actor executes $.22$, whereas $F(.9,1)=.25$. Differences from the separate command one are not runtime interventions of the feasible actor.

The final 17-node trajectory has one input-binding change; 44 of 68 common node--stage signatures change in the first backward update. These finite counts do not identify every switching surface. Offline actor construction, exact verification, reference preparation and online QP evaluation are timed separately. Tracked Python allocation excludes native memory and reference/verification costs.

Scalar all-state losses are certified by splitting at rollout breakpoints and optimal-reference boundaries, then checking endpoints and interior quadratic extrema. Planar checks use exact polygon intersections and quadratic extrema. Rational/symbolic calculations verify feasibility, KKT identities, combined error inequalities, the finite-horizon recursion, obstruction formulas and weighted integrals. Exact certificates and full check counts were recorded during validation. These checks support the analytical proofs rather than replace them.

\subsection{Minimax perturbation and nested action fibers}\label{S-sec:minimaxnumerics}
For \eqref{S-eq:minimaxexample}, twelve combinations
$\eta\in\{0,1/100,3/100,1/20\}$ and $\delta_u\in\{0,1/20,1/10\}$
are checked by exact rational piecewise-polynomial maximization. The constrained branch minimizers and the deployed clipped identity are split at every clipping and symmetry breakpoint. Each quadratic gap is maximized at its endpoints and interior stationary points. All cases give the proved floor $(1-2\eta)^2/7$, ranging from $1/7$ to $81/700$.
The nested-fiber lower bound can become zero while the exact floor stays positive. Thus disappearance of this sufficient certificate does not establish that the obstruction has vanished. The symbolic interval formulas and extrema were evaluated separately.

\subsection{A certified robust policy-iteration calculation}\label{S-sec:minimaxPI}
To test the minimax recursion itself, take $x^+=ax+u+w$, $a\in[.7,.8]$, $|w|\le1/200$, $X_s=[-1,1]$, $U=[-.35,.35]$, $T=2$, $\ell=x^2+.1u^2$ and $\phi=0$. Start with $\pi_0=0$ and the feasible old last-stage actor $\pi_1(x)=.35(1-|x|)$. Its value is
$V_1^\pi(y)=y^2+(49/4000)(1-|y|)^2$.
At $x=u=0$ the worst continuation value occurs at $w=0$, strictly above the two values at $w=\pm1/200$. This supplies a concrete failure of original-uncertainty-vertex maximization for a frozen nonconvex continuation.

The implemented oracle includes both uncertain successor endpoints and every old-policy kink inside their interval. Action intervals are split where these endpoints cross a kink. On each interval the robust objective is a maximum of convex rational quadratics. A numerical minimizer proposes a rational action; supporting tangent lines of all branch quadratics give an exact lower bound by a one-dimensional linear minimax solve. Minimizing those lower bounds over all intervals certifies the global nodal gap. Thus numerical search proposes the label, while a separate rational inequality establishes the tolerance.

The first simultaneous sweep makes the last-stage actor zero; the second uses this updated optimal tail. In both sweeps the first-stage labels are interpolated on 9, 17 or 33 nodes. The exact robust optimal last-stage value is $x^2$. For $x\ge0$ the optimal first action is $-.75x$ up to $x=.2$, then $-(.8x+.005)/1.1$ up to $x=.475$, and then $-.35$; reflect this policy oddly for negative states. These formulas minimize the convex worst-endpoint quadratic and satisfy the robust state constraints. Splitting the actor and reference pieces gives an exact all-state maximum value loss, including interior quadratic extrema.

\begin{table}[tbp]\centering\small
\caption{Robust PI with a certified minimax nodal oracle. The value gap is maximized exactly on the entire interval. The deliberately conservative theorem bound uses $L_0^R\le18/5$, mesh diameter $2/(n-1)$, and first-sweep old-tail error $49/4000$.}\label{S-tab:minimax}

\begin{tabular}{@{}rrrrr@{}}\toprule
Nodes & Sweep & Nodal gap certificate & Uniform value gap & Recursion bound\\\midrule
9 & 1 & 7.08e-13 & 0.0003353 & 0.91225\\
9 & 2 & 0.00e+00 & 0.0002975 & 0.90000\\
17 & 1 & 4.21e-12 & 0.0003084 & 0.46225\\
17 & 2 & 4.15e-12 & 0.0002424 & 0.45000\\
33 & 1 & 1.63e-11 & 0.0002821 & 0.23725\\
33 & 2 & 2.26e-10 & 0.0001558 & 0.22500\\
\bottomrule\end{tabular}
\end{table}
The restriction price is zero here. The table separates oracle accuracy, interpolation error and the old-tail term, and shows how loose the general recursion can be. It is a small certified example, not a high-dimensional minimax-solver benchmark.

\subsection{Offline construction, online evaluation and dimension}\label{S-sec:scaling}
To measure the interpolation architecture separately from a nonconvex frozen-policy oracle, consider
\[
\begin{gathered}
A_d=.98I_d+.06\operatorname{tridiag}(1,0,1),\quad B=I_d,\\
X_s=[-1,1]^d,\quad U=[-.35,.35]^d,\quad
\ell=\|x\|^2+.1\|u\|^2,\quad\phi=\|x\|^2.
\end{gathered}
\]
The backup $u=-.2x$ has row-sum bound at most $.90$, proving invariance for all reported dimensions. Ten cases vary $d=2,3,4$, horizon $T=4,8,12$ and grid size $n$. Every vertex label is obtained from a freshly solved convex trajectory QP, with all predicted state constraints. These are \emph{optimal-QP-label interpolants}, the natural deployment comparator from Table~\ref{S-tab:results}; their construction times are not timings of globally certified simultaneous PI solves.

We use OSQP 1.0.5 \cite{osqp} with absolute and relative tolerances $10^{-9}$, polishing, a cached matrix factorization and warm starts. Primary QP residuals are recorded, and 24 independently initialized SLSQP solves compare objective values. The same 256 uniformly generated test states are used for all meshes at a fixed dimension. Three repeated batches record median and 95th-percentile query times. Timing includes the Python parameter update and residual check for the QP and point location for the interpolant; solver setup is excluded from online query time and recorded separately. Execution uses Python 3.12.14 on Linux with an AMD EPYC 9V74 virtual CPU and one BLAS/OpenMP thread. CPU allocation and shared-host load can affect timings. This is a reproducible software benchmark, not a hardware-independent timing bound.

\begin{table}[tbp]\centering\scriptsize
\caption{First-stage optimal-label construction and online query costs. Build time excludes QP setup and construction of other tail actors. The maximum $Q^*$ gap is sampled on 256 states, not an all-state bound. Label storage counts only dense floating-point labels.}\label{S-tab:scaling}

\ifdefined\ShowChanges\color{blue}\fi
\begin{tabular}{@{}rrrrrrrr@{}}\toprule
$d/T/n$ & Vertices & Build (s) & Actor ($\mu$s) & QP ($\mu$s) & Ratio & Max. $Q^*$ gap & Label KiB\\\midrule
2/4/5 & 25 & 0.002 & 23.4 & 73.8 & 3.16 & 0.0176 & 0.39\\
2/8/5 & 25 & 0.003 & 23.5 & 92.4 & 3.93 & 0.0176 & 0.39\\
2/8/9 & 81 & 0.007 & 23.8 & 93.0 & 3.91 & 0.0100 & 1.27\\
2/8/17 & 289 & 0.026 & 23.7 & 93.2 & 3.92 & 0.0022 & 4.52\\
2/12/9 & 81 & 0.011 & 24.1 & 132.2 & 5.49 & 0.0100 & 1.27\\
3/8/3 & 27 & 0.004 & 26.3 & 131.1 & 4.99 & 0.3076 & 0.63\\
3/8/5 & 125 & 0.018 & 26.6 & 132.0 & 4.95 & 0.0319 & 2.93\\
3/8/7 & 343 & 0.048 & 27.1 & 139.9 & 5.17 & 0.0266 & 8.04\\
4/8/3 & 81 & 0.016 & 30.0 & 185.6 & 6.20 & 0.3994 & 2.53\\
4/8/5 & 625 & 0.164 & 30.8 & 195.3 & 6.35 & 0.0413 & 19.53\\
\bottomrule\end{tabular}
\end{table}

For each test state the first-action performance diagnostic is
$Q_0^*(x,\pi_0(x))-V_0^*(x)$, evaluated by an independent optimal-tail QP.
It is different from the actual value of an entire interpolated policy. For the three $d=2,T=8$ meshes, all tail actors are also constructed and the full $T$-stage value loss is evaluated at 64 common test states. These losses are stored separately in the CSV. The largest measured one-step constraint residual remains at floating roundoff. The general feasibility certificate would require exact or validated nodal labels; small floating residuals alone are not substituted for that premise.

\begin{figure}[tbp]\centering
\includegraphics[width=\linewidth]{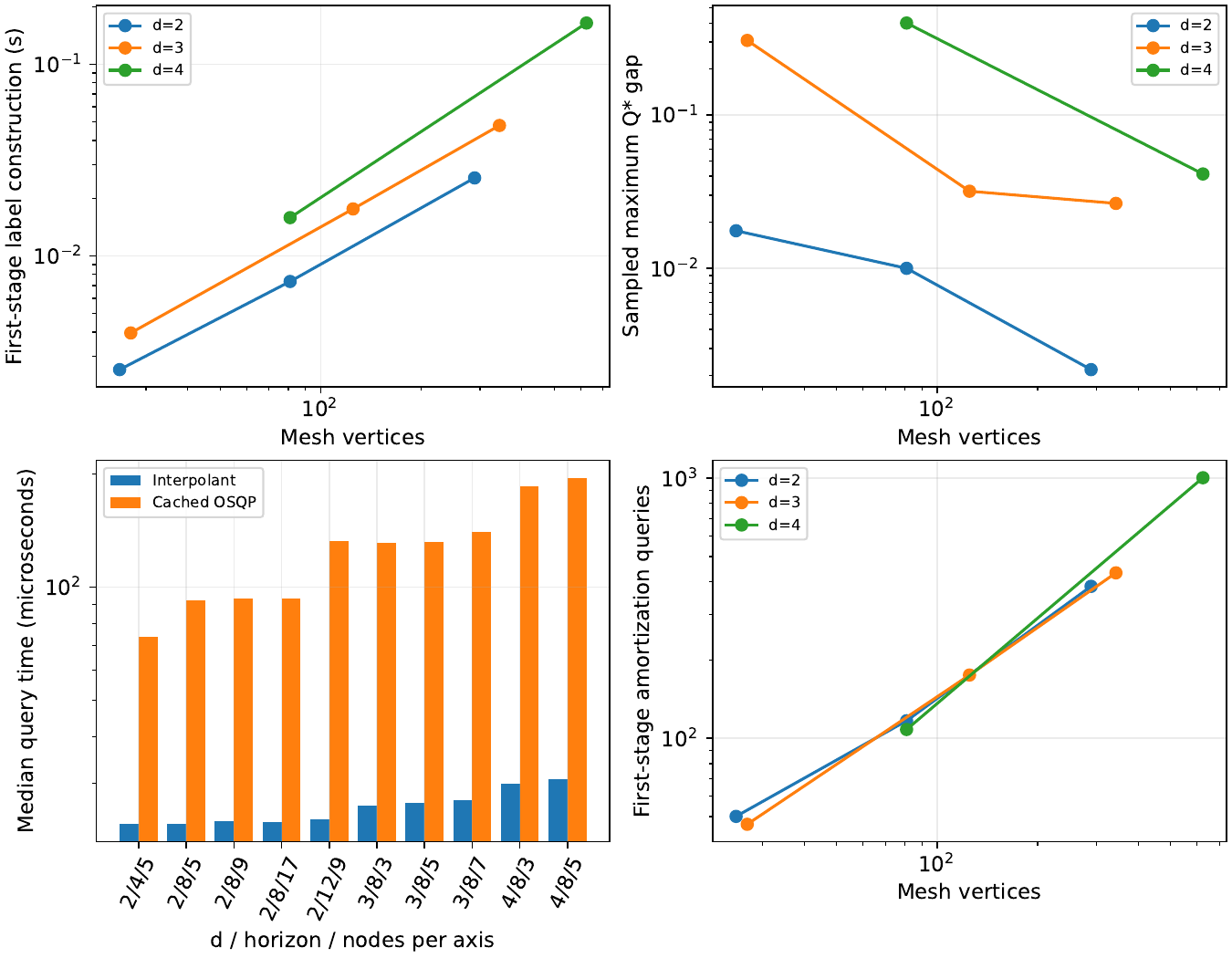}
\caption{\changed{Construction cost, sampled first-action performance loss, online query time and first-stage amortization count. Curves use horizon eight; the timing panel also includes the horizon sweep. Faster online interpolation is purchased with offline labels and approximation error.}}\label{S-fig:scaling}
\end{figure}

On a tensor grid, implicit Freudenthal point location requires sorting $d$ local coordinates and accessing $d+1$ labels. The stored labels occupy $dn^d$ numbers; explicit storage of all $d!(n-1)^d$ simplices is unnecessary in this implementation. Nevertheless the vertex count grows exponentially with dimension. The measured amortization count is
$(t_{\rm setup}+t_{\rm labels})/(t_{\rm QP}-t_{\rm actor})$ when its denominator is positive. This first-stage diagnostic excludes full-tail construction and is not a break-even theorem for PI, training or verification. Table~\ref{S-tab:scaling} supports an online evaluation advantage for these fixed problems; it does not establish improved sample complexity or scalable global policy improvement.

\subsection{Unknown plant, bounded disturbances and receding-horizon execution}\label{S-sec:robustnumerics}
We now test the contraction certificate with model uncertainty and repeated deployment, separately from minimax value optimization.

The uncertain plant is
\begin{equation}\label{S-eq:robustexperiment}
A(\theta)=\begin{pmatrix}1.02&.08\\-.06&.96\end{pmatrix}+\theta I_2,
\quad B(b)=bI_2,\quad
\theta\in[-.04,.04],\quad b\in[.96,1.04].
\end{equation}
Use $X_s=[-1,1]^2$, $U=[-.5,.5]^2$, $\alpha=41/50$, and disturbance levels $\delta=0,.01,.03$. The common backup $K=-7I_2/20$ satisfies
$\max\|A(\theta)+B(b)K\|_\infty=201/250<41/50$ exactly.
Thus all three disturbance bounds satisfy $\alpha+\delta<1$.
For numerical rollouts the fixed unknown parameter is $(\theta_*,b_*)=(1/40,51/50)$; it is not supplied to either nominal MPC or policy construction.

Sixteen offline transitions with exact state/input regressors and residual bounded by $1/100$ define \eqref{S-eq:membership}. Rational half-space intersections produce a six-vertex posterior containing the true parameter. Its area is approximately $0.9253\%$ of the prior rectangle. This is a deterministic consistency calculation for this dataset, not a statistical confidence or asymptotic identification result. Safe online acquisition of those transitions is not assumed.

At each mesh vertex, a nominal four-step MPC command is computed at the model-vertex barycenter, with $\ell(x,u)=\|x\|^2+20\|u\|^2$ and $\phi(x)=\|x\|^2$. Its rationalized command is projected exactly onto \eqref{eq:contractC}; here $b>0$ makes this set a rectangle. The exact stored labels, not the floating MPC commands, define the certificate. Meshes with $n=5,9,17$ nodes per axis are split along diagonals aligned with $x_1=x_2$ and $x_1=-x_2$. Every triangle is checked to lie in a linearity cone of $\|x\|_\infty$.
There are 7,900 exact coordinate/model inequalities and 1,344 exact cone checks across the prior and posterior meshes. Theorem~\ref{thm:ISS} extends these finite certificates to every state, every convex combination of models and every admissible disturbance. Independent floating tests also evaluate the implemented interpolant at every stored vertex and at 6,144 interior state/model-mixture pairs.

Seven controllers are compared with identical initial states and disturbance seeds: nominal receding-horizon MPC; the same proposal followed by online contraction projection; prior-set interpolation; three posterior-set mesh sizes; and the linear backup. Each has 24 trajectories of 60 steps for each disturbance level, giving 30,240 transitions. Twenty seeds use uniform bounded disturbances; four use disturbances aligned with the nominal successor to stress the norm bound. The contraction-filter and mesh controllers have no observed constraint or ISS-bound violation; the exact label/cone certificate supplies their all-state guarantee. Nominal MPC is feasible on these sampled trajectories but does not satisfy the stricter $\alpha$-contraction inequality. The cost comparison uses the true closed-loop trajectories and the same quadratic stage cost, not frozen-tail defects.

\begin{table}[tbp]\centering\small
\caption{Sixty-step closed-loop results for $\delta=.03$. Costs are averages over 24 common initial states/disturbance seeds. Terminal norm and ISS residual are maxima; these are sampled trajectory statistics. The ISS envelope uses $\alpha=.82$ and has ultimate radius $1/6$.}\label{S-tab:robust}

\ifdefined\ShowChanges\color{blue}\fi
\begin{tabular}{@{}lrrrr@{}}\toprule
Method & Mean cost & Max. terminal $V$ & Max. ISS residual & Median ($\mu$s)\\\midrule
Nominal MPC & 5.0792 & 0.2770 & 0.0934 & 51.4\\
Online contraction filter & 4.6894 & 0.1641 & 0.0000 & 111.5\\
Prior mesh, $n=17$ & 4.6216 & 0.1465 & 0.0000 & 17.8\\
Posterior mesh, $n=5$ & 4.6255 & 0.1641 & 0.0000 & 17.4\\
Posterior mesh, $n=9$ & 4.6505 & 0.1641 & 0.0000 & 17.4\\
Posterior mesh, $n=17$ & 4.6741 & 0.1641 & 0.0000 & 17.7\\
Linear backup & 4.6807 & 0.1122 & 0.0000 & 0.7\\
\bottomrule\end{tabular}
\end{table}

\begin{figure}[tbp]\centering
\includegraphics[width=\linewidth]{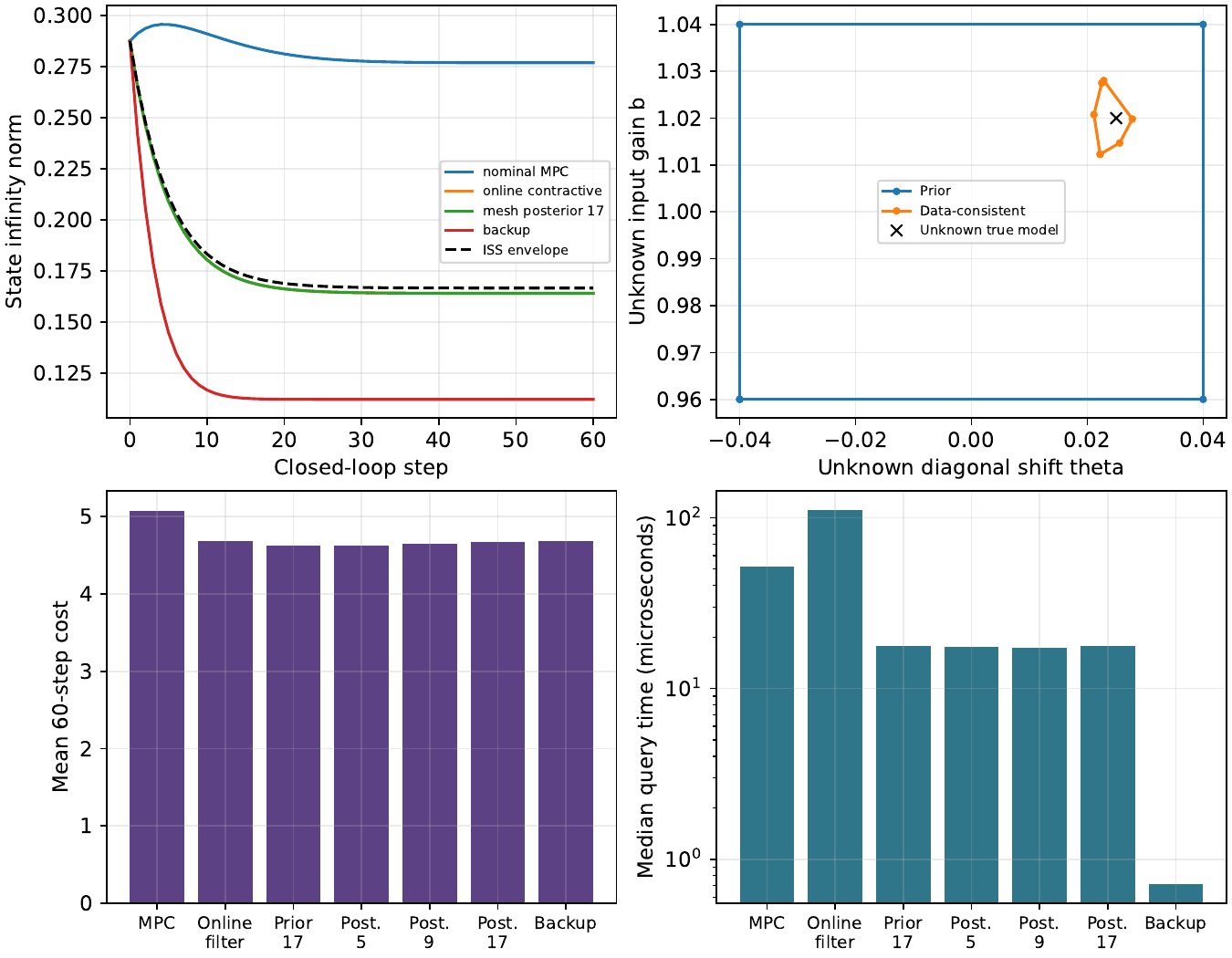}
\caption{\changed{Bounded-disturbance deployment, set-membership contraction of model uncertainty, actual accumulated costs and online query times at $\delta=.03$. The upper-left trajectory uses an aligned disturbance sequence. The linear backup is a valid fast comparator; a more expressive actor is not automatically faster or cheaper than that backup.}}\label{S-fig:robust}
\end{figure}

A separate boundary stress test uses outward commands rather than the stabilizing MPC proposal, so a benign trajectory distribution cannot hide unsafe projection behavior. On a $41\times41$ state grid, all four prior model vertices and the analytic worst disturbance norm are checked. Input-only clipping, nominal state projection, robust state projection and robust contraction projection are compared in Table~\ref{S-tab:stress}.
Robust state projection preserves constraints but can fail the requested contraction; the stronger filter preserves both. This distinction is why invariance and stability require separate tests.

\begin{table}[tbp]\centering\small
\caption{Boundary stress test at $\delta=.03$. Values are maxima on the stated state/model test set, with the disturbance maximum evaluated analytically. Roundoff below $10^{-12}$ is printed as zero.}\label{S-tab:stress}
\begin{tabular}{@{}lrr@{}}\toprule
Filter & Maximum state violation & Maximum contraction excess\\\midrule
Input clipping & 0.6900 & 0.8400\\
Nominal state projection & 0.0537 & 0.6480\\
Robust state projection & 0.0000 & 0.6420\\
Robust contraction projection & 0.0000 & 0.0000\\
\bottomrule\end{tabular}
\end{table}

Finally, 64 runs of 80 steps combine adversarial switching among the prior model vertices, state-directed disturbance $\delta=.03$, and input-feasible actuation error bounded by $\rho=.01$. Every step is checked against the error-aware envelope from Theorem~\ref{thm:ISS}, whose effective disturbance is $.03+1.04(.01)=.0404$ and ultimate radius $.0404/.18$. The \changed{one-dimensional counterexample following Theorem~\ref{thm:ISS} in the main article} separately demonstrates why nodal contraction on a mesh crossing the norm cones is insufficient. These tests complement the analytical certificate; they do not replace its model-containment, disturbance-bound or input-feasibility assumptions.

\subsection{Separate verification of the stored certificates}\label{S-sup:verification}
\changed{The certificate checker uses only Python's standard library and exact \texttt{Fraction} arithmetic. It reads the stored certificate data, not the generating modules. For the coupled example it reconstructs the affine input extrema and model margins and verifies the central $1/7$ gap. For each minimax label it reconstructs all uncertainty-endpoint and continuation-kink branches, obtains global interval lower bounds by rational subgradient bisection and tangent envelopes, and compares them with the feasible label's exact upper value. It separately maximizes the updated-policy loss against the analytic optimal reference over the whole interval.}

\changed{For deployment, every stored input bound, model-vertex contraction inequality and simplex cone condition is checked exactly. The identification halfspaces are reconstructed from the recorded transitions and residual bound; their feasible intersections, posterior polygon, area and true-model containment are compared with the record. These checks verify the recorded finite certificates under their stated model and data assumptions. They neither formally verify every analytical proof nor turn sampled timing or trajectory diagnostics into all-state theorems.}

\section{Finite bounds for the optimal-value modulus}\label{S-app:constants}
This appendix makes the modulus used in the construction explicit. For a fixed nonzero inequality matrix $M$, let $\mathcal J$ contain all nonempty linearly independent row subsets. One admissible Euclidean Hoffman constant is
\begin{equation}\label{S-eq:Hbound}
H(M)=\max_{J\in\mathcal J}\sigma_{\min}(M_J)^{-1}.
\end{equation}
To verify this conservative bound, take $P=\{z:Mz\le b\}\neq\varnothing$, an arbitrary $z$, and $p=\Pj_Pz$. The projection normal $d=z-p$ is in the cone of the active row normals. If $d\ne0$, a minimal conic representation gives $d=M_J^\top\lambda$ with $\lambda\ge0$ and independent active rows $J$. Then
\[
\norm d^2=\lambda^\top(M_Jz-b_J)
\le\norm\lambda\norm{(M_Jz-b_J)_+},\qquad
\norm\lambda\le\norm d/\sigma_{\min}(M_J).
\]
Cancel $\norm d$ and use the full residual vector. If $d=0$ the bound is immediate. If $M=0$ and the system is feasible, take $H=0$. Redundant or dependent active constraints cause no difficulty; we select a subset only for the bound, not as a constraint qualification imposed on the controller.

For rational $M$, each positive-definite rational matrix $M_JM_J^\top$ has
\[
\sigma_{\min}(M_J)^{-1}
\le\sqrt{\operatorname{tr}[(M_JM_J^\top)^{-1}]},
\]
so a rational upper rounding yields a finite computable certificate. Row-subset enumeration may be expensive, and constraint row scaling affects the bound. Equalities can be represented by paired inequalities; all constants concern the chosen representation.

If the condensed cost is
\[
f_t(x,z)=\tfrac12\begin{pmatrix}x\\z\end{pmatrix}^{\!\top}
\begin{pmatrix}K_{xx}&K_{xz}\\K_{zx}&K_{zz}\end{pmatrix}
\begin{pmatrix}x\\z\end{pmatrix}+k_x^\top x+k_z^\top z+c,
\]
choose radii
\[
R_x\ge\sup_{x\in X_s}\lVert x\rVert,\qquad
R_z\ge\sup_{z\in U^{T-t}}\lVert z\rVert.
\]
Then
\[
L_{x,t}\le\norm{K_{xx}}R_x+\norm{K_{xz}}R_z+\norm{k_x},\qquad
L_{z,t}\le\norm{K_{zx}}R_x+\norm{K_{zz}}R_z+\norm{k_z}.
\]
Frobenius norms and rational upward bounds can replace spectral norms. Together with \eqref{eq:optimalLip}, these give constants from known data. The condensed quadratic is evaluated on the bounding product even when some pairs there are infeasible; that is legitimate because it is a globally defined polynomial. For an effective exact-arithmetic implementation of the finite construction, data and mesh descriptions must be computably represented, for example rational. The theoretical inequalities themselves allow arbitrary fixed real data.

For a lower-dimensional example, take $X_s=\{(\xi,0):-1\le\xi\le1\}$, $A=\operatorname{diag}(4/5,0)$, $B=(1,0)^\top$ and $U=[-1/4,1/4]$. The orthonormal coordinate $x=(\xi,0)$ reduces the feasible-map and value estimates to one dimension without changing Euclidean distances. With general coordinates $x=x_r+R\xi$, the coordinate norm factors must be included unless $R$ is orthonormal. The Hoffman constants concern a fixed inequality representation; they are not asserted invariant under row rescaling or arbitrary changes of norm.

\section{Comparison of the mathematical statements}\label{S-app:comparison}
The comparison below identifies the closest guarantees and the additional question addressed here. Standard interpolation, Bellman propagation and Lyapunov arguments retain their established roles.
\small
\begin{longtable}{@{}P{.22\textwidth}P{.35\textwidth}P{.38\textwidth}@{}}
\caption{Nearest mathematical guarantees and the distinction from the present statements.}\label{S-tab:audit}\\
\toprule Source & Established guarantee & Distinction here\\\midrule\endfirsthead
\toprule Source & Established guarantee & Distinction here\\\midrule\endhead
\bottomrule\endfoot
Jones--Morari \cite{jones}
& Lemma 17/Corollary 18: barycentric feasibility; Lemma 19: optimal/interpolated value sandwich.
& Our labels use a frozen current policy, while deployment changes its continuation. The transfer recursion retains both tail errors; the obstruction is a separate statement.\\[4pt]
Bhandari--Russo \cite{bhandari}; Chen--Zhao \cite{chen2026}
& Weighted improvement closure and approximate-closure error bounds; failure of closure despite containing an optimum is prior art.
& We quantify a uniform floor over continuous feasible actors under projection. Weighted conclusions require the additional switch-band, density and branch-extension assumptions.\\[4pt]
Castellano et al.\ \cite{castellano}
& Nonparametric improvement and coverage guarantees using expert optimal-value information.
& Here nodal targets use the current policy and known model. Coverage alone does not imply continuous-class attainability of the frozen target.\\[4pt]
Castellano--Pan--Mallada \cite{castellano_mpc}
& Proposition 3: feasibility; Theorems 1--2: performance under conservative optimal data, coverage, successor closure and $\gamma L_f<1$.
& Their Definition 1 selects a stored action and need not be continuous. Our actors are continuous and time-dependent, with finite-horizon old/new-tail propagation.\\[4pt]
Lin et al.\ \cite{lin}; Gros et al.\ \cite{gros}; Markgraf et al.\ \cite{markgraf}
& Feasible action correction/regression and analysis of projection-induced sensitivity distortions.
& The frozen global objective may be nonsmooth and nonconvex; the construction uses convex $Q^*$ and certified global labels instead of a smooth realizable greedy map.\\[4pt]
Rubagotti--Barcelli--Bemporad \cite{rubagotti}
& Theorems 5.5 and 6.1: robust MPC and its simplicial approximation preserve feasibility and convergence under stated disturbance and approximation-error bounds.
& Theorem~\ref{thm:ISS} uses a prescribed norm, cone-compatible mesh and common vertex inequalities. The quantified frozen-target obstruction and minimax restriction-price recursion are separate statements.\\[4pt]
Wabersich--Zeilinger \cite{wabersich}; Didier et al.\ \cite{didier}
& Predictive safety under uncertainty and stability filtering with an implicit trajectory-based Lyapunov function.
& A prescribed polyhedral norm and compatible mesh yield a finite nodal certificate here, under stronger structural assumptions. They do not replace the general nonlinear predictive-filter framework.\\
\end{longtable}
\normalsize
The distinctions concern the compared mathematical objects. Jones--Morari's Lemma 19 bounds the cost of an interpolated optimal input sequence; Theorem~\ref{thm:transfer} bounds a feedback update formed from frozen old-policy labels while its continuation also changes. Rubagotti--Barcelli--Bemporad's Theorem 6.1 transfers robust MPC guarantees through a controlled approximation error; Theorem~\ref{thm:ISS} instead imposes a common norm-contraction certificate directly on the deployed labels. Interpolation and Lyapunov reasoning are established tools in both comparisons. The positive uniform floors in Theorems~\ref{thm:barrier} and~\ref{thm:coupled}, their perturbation bounds, and the conditional weighted tradeoff are the structural conclusions developed here.
QP-layer differentiation \cite{amos} and Lyapunov-based policy learning \cite{chow} address related architectures without implying the present obstruction.


\clearpage
\begin{thebibliography}{99}
\bibitem{gros} S. Gros, M. Zanon, and A. Bemporad,
\emph{Safe Reinforcement Learning via Projection on a Safe Set: How to Achieve Optimality?}, IFAC-PapersOnLine 53(2) (2020), 8076--8081.
\url{https://doi.org/10.1016/j.ifacol.2020.12.2276}.

\bibitem{lin} J.-L. Lin, W. Hung, S.-H. Yang, P.-C. Hsieh, and X. Liu,
\emph{Escaping from Zero Gradient: Revisiting Action-Constrained Reinforcement Learning via Frank-Wolfe Policy Optimization}, UAI, PMLR 161 (2021), 397--407.
\url{https://proceedings.mlr.press/v161/lin21b/lin21b.pdf}.

\bibitem{markgraf} H. Markgraf, S. Sawant, H. Krasowski, L. Sch\"afer, S. Gros, and M. Althoff,
\emph{Safe Reinforcement Learning using Action Projection: Safeguard the Policy or the Environment?}, arXiv:2509.12833v2, revised 16 April 2026.
\url{https://arxiv.org/html/2509.12833v2}.

\bibitem{bhandari} J. Bhandari and D. Russo,
\emph{Global Optimality Guarantees for Policy Gradient Methods}, Operations Research 72(5) (2024), 1906--1927.
\url{https://doi.org/10.1287/opre.2021.0014}.

\bibitem{chen2026} X. Chen and M. Zhao,
\emph{Benign Nonconvex Landscape for Policy Optimization: Infinite-Horizon Discounted MDPs with General State and Action Spaces}, arXiv:2609.21433v1, September 2026. Preprint.
\url{https://arxiv.org/html/2609.21433v1}.

\bibitem{Bemporad2002ExplicitLQR}
A.~Bemporad, M.~Morari, V.~Dua, and E.~N.~Pistikopoulos,
\emph{The explicit linear quadratic regulator for constrained systems},
Automatica, 38(1) (2002), pp.~3--20.
\url{https://doi.org/10.1016/S0005-1098(01)00174-1}.

\bibitem{jones} C. N. Jones and M. Morari,
\emph{Polytopic Approximation of Explicit Model Predictive Controllers}, IEEE Transactions on Automatic Control 55(11) (2010), 2542--2553.
\url{https://doi.org/10.1109/TAC.2010.2047437}.

\bibitem{Hertneck2018ApproxMPC}
M.~Hertneck, J.~K\"ohler, S.~Trimpe, and F.~Allg\"ower,
\emph{Learning an approximate model predictive controller
with guarantees},
IEEE Control Systems Letters,
2(3) (2018), pp.~543--548.
\url{https://doi.org/10.1109/LCSYS.2018.2843682}.

\bibitem{castellano} A. Castellano, S. Rezaei, J. Markowitz, and E. Mallada,
\emph{Nonparametric Policy Improvement in Continuous Action Spaces via Expert Demonstrations}, Reinforcement Learning Journal 6 (2025), 1158--1179.
\url{https://mallada.ece.jhu.edu/pubs/2025-RLC-CRMM.pdf}.

\bibitem{castellano_mpc} A. Castellano, S. Pan, and E. Mallada,
\emph{Data-driven Acceleration of MPC with Guarantees}, Proceedings of the 8th Annual Learning for Dynamics and Control Conference, PMLR 331 (2026), 1339--1362.
\url{https://proceedings.mlr.press/v331/castellano26a.html}.

\bibitem{bertsekas} D. P. Bertsekas,
\emph{Dynamic Programming and Suboptimal Control: A Survey from ADP to MPC}, European Journal of Control 11(4--5) (2005), 310--334.
\url{https://doi.org/10.3166/ejc.11.310-334}.

\bibitem{scherrer} B. Scherrer, M. Ghavamzadeh, V. Gabillon, B. Lesner, and M. Geist,
\emph{Approximate Modified Policy Iteration and its Application to the Game of Tetris}, JMLR 16 (2015), 1629--1676.
\url{https://jmlr.org/papers/v16/scherrer15a.html}.

\bibitem{didier} A. Didier, A. Zanelli, K. P. Wabersich, and M. N. Zeilinger,
\emph{Predictive stability filters for nonlinear dynamical systems affected by disturbances}, IFAC-PapersOnLine 58(18) (2024), 200--207.
\url{https://doi.org/10.1016/j.ifacol.2024.09.031}.

\bibitem{giesl} P. Giesl and S. Hafstein,
\emph{Triangulations and Error Estimates for Interpolating Lyapunov Functions}, SN Computer Science 4 (2023), 364.
\url{https://doi.org/10.1007/s42979-023-01777-2}.

\bibitem{rubagotti} M. Rubagotti, D. Barcelli, and A. Bemporad,
\emph{Robust explicit model predictive control via regular piecewise-affine approximation}, International Journal of Control 87(12) (2014), 2583--2593.
\url{https://doi.org/10.1080/00207179.2014.935958}.

\bibitem{wabersich} K. P. Wabersich and M. N. Zeilinger,
\emph{A predictive safety filter for learning-based control of constrained nonlinear dynamical systems}, Automatica 129 (2021), 109597.
\url{https://doi.org/10.1016/j.automatica.2021.109597}.

\bibitem{chow} Y. Chow, O. Nachum, A. Faust, E. Due\~nez-Guzman, and M. Ghavamzadeh,
\emph{Safe Policy Learning for Continuous Control}, CoRL 2020, PMLR 155 (2021), 801--821.
\url{https://proceedings.mlr.press/v155/chow21a.html}.

\bibitem{amos} B. Amos and J. Z. Kolter,
\emph{OptNet: Differentiable Optimization as a Layer in Neural Networks}, ICML, PMLR 70 (2017), 136--145.
\url{https://proceedings.mlr.press/v70/amos17a.html}.

\bibitem{Lazaric2016CBPI}
A.~Lazaric, M.~Ghavamzadeh, and R.~Munos,
\emph{Analysis of classification-based policy iteration algorithms},
Journal of Machine Learning Research,
17(19) (2016), pp.~1--30.
\url{https://jmlr.org/papers/v17/10-364.html}.

\bibitem{Farahmand2015CAPI}
A.~M.~Farahmand, D.~Precup, A.~M.~S.~Barreto,
and M.~Ghavamzadeh,
\emph{Classification-based approximate policy iteration},
IEEE Transactions on Automatic Control,
60(11) (2015), pp.~2989--2993.
\url{https://doi.org/10.1109/TAC.2015.2418411}.

\bibitem{Munos2007Lp}
R.~Munos,
\emph{Performance bounds in $L_p$-norm for approximate value iteration},
SIAM Journal on Control and Optimization,
46(2) (2007), pp.~541--561.
\url{https://doi.org/10.1137/040614384}.

\bibitem{MunosSzepesvari2008FVI}
R.~Munos and C.~Szepesv\'ari,
\emph{Finite-time bounds for fitted value iteration},
Journal of Machine Learning Research,
9 (2008), pp.~815--857.
\url{https://jmlr.org/papers/v9/munos08a.html}.

\bibitem{hoffman} A. J. Hoffman,
\emph{On Approximate Solutions of Systems of Linear Inequalities}, Journal of Research of the National Bureau of Standards 49(4) (1952), 263--265.
\url{https://nvlpubs.nist.gov/nistpubs/jres/049/4/V49.N04.A05.pdf}.

\bibitem{GutmanCwikel1986}
P.-O.~Gutman and M.~Cwikel,
\emph{Admissible sets and feedback control for discrete-time
linear dynamical systems with bounded controls and states},
IEEE Transactions on Automatic Control,
31(4) (1986), pp.~373--376.
\url{https://doi.org/10.1109/TAC.1986.1104270}.

\bibitem{Blanchini1995}
F.~Blanchini,
\emph{Nonquadratic Lyapunov functions for robust control},
Automatica, 31(3) (1995), pp.~451--461.
\url{https://doi.org/10.1016/0005-1098(94)00133-4}.

\bibitem{BlanchiniMiani2015}
F.~Blanchini and S.~Miani,
\emph{Set-Theoretic Methods in Control},
2nd ed., Birkh\"auser, Cham, 2015.
\url{https://doi.org/10.1007/978-3-319-17933-9}.

\bibitem{osqp} B. Stellato, G. Banjac, P. Goulart, A. Bemporad, and S. Boyd,
\emph{OSQP: an operator splitting solver for quadratic programs}, Mathematical Programming Computation 12 (2020), 637--672.
\url{https://doi.org/10.1007/s12532-020-00179-2}.

\end{thebibliography}
\end{document}